\documentclass[11pt]{amsart}

\usepackage{amssymb,verbatim}
\usepackage{amsmath,amsfonts}
\usepackage[mathscr]{euscript} 
\usepackage{amsthm}
\usepackage{url}
\usepackage{graphicx} 
\usepackage{enumitem} 
\usepackage{hyperref}

\hypersetup{colorlinks} 
\usepackage{bbm} 
\usepackage{bm} 
\usepackage{mathrsfs} 
\usepackage{cancel} 

\usepackage[colorinlistoftodos]{todonotes}

\RequirePackage{cleveref}
\usepackage{hypcap}
\hypersetup{colorlinks=true, citecolor=darkblue, linkcolor=darkblue}
\definecolor{darkblue}{rgb}{0.0,0,0.7}
\newcommand{\darkblue}{\color{darkblue}}

\definecolor{darkred}{rgb}{0.68,0,0}

\definecolor{darkgreen}{rgb}{0,.28,0}

\definecolor{magenta}{rgb}{.36, 0, .36}

\newcommand{\defn}[1]{\emph{\darkblue #1}}

\setlist[enumerate]{
	label=\textnormal{({\roman*})},
	ref={\roman*}}

\makeatletter
\def\th@plain{%
	\thm@notefont{}
	\itshape 
}
\def\th@definition{%
	\thm@notefont{}
	\normalfont 
}
\makeatother

\newtheorem{thm}{Theorem}[section]
\newtheorem{lemma}[thm]{Lemma}

\newtheorem*{claim*}{Claim}

\newtheorem{conv}[thm]{Convention}

\theoremstyle{definition}

\numberwithin{figure}{section}
\numberwithin{equation}{section}

\def\nn{\mathbb N}

\def\k{\kappa}

\def\<{\langle}
\def\>{\rangle}

\def\0{{\mathbf 0}}

\def\.{\hskip.06cm}
\def\ts{\hskip.03cm}

\newcommand{\SYT}{\operatorname{{\rm SYT}}}

\def\.{\hskip.06cm}
\def\ts{\hskip.03cm}

\newcommand{\textsu}[1]{\textup{\textsf{#1}}}

\newcommand{\ComCla}[1]{\textup{\textsu{#1}}}

\newcommand{\sharpP}{\ComCla{\#P}}
\newcommand{\SP}{\ComCla{\#P}}

\newcommand{\GapP}{\ComCla{GapP}}

\newcommand{\FP}{\ComCla{FP}}

\def\SP{\sharpP}
\newcommand{\gshort}{g_{\le3}(\lambda,\mu,\nu)}
\newcommand{\gid}{g_{\mathrm{id}}(\lambda,\mu,\nu)}
\newcommand{\arxiv}[1]{\href{https://arxiv.org/abs/#1}{\texttt{arXiv:#1}}}

\theoremstyle{plain}
\newtheorem{theorem}[thm]{Theorem}
\newtheorem{proposition}[thm]{Proposition}
\newtheorem{corollary}[thm]{Corollary}
\theoremstyle{definition}

\hypersetup{urlcolor=darkblue,
 pdftitle={Almost all Kronecker coefficients have a combinatorial interpretation},
 pdfauthor={Igor Pak and Zachary Slonim},
 pdfsubject={Kronecker coefficients, character-table row sums, and counting complexity}}

\title[Almost all Kronecker coefficients]{Almost all Kronecker coefficients\\
have a combinatorial interpretation}
\author[Igor Pak]{Igor Pak$^\star$}
\author[Zachary Slonim]{Zachary Slonim$^\star$}
\date{December 16, 2026}
\thanks{\thinspace $^\star$Department of Mathematics, UCLA, Los Angeles, CA 90095, USA}
\thanks{Emails: \texttt{pak@math.ucla.edu} and \texttt{zachslonim@math.ucla.edu}.}

\begin{document}
\begin{abstract}
We give a combinatorial interpretation of almost all Kronecker
coefficients.  A single \ts $\sharpP$ \ts function agrees with the
coefficient on a fraction \ts $1-O(1/n)$ \ts of all triples of partitions
of~$n$, and with probability tending to one under Plancherel measure.
We also prove that every row sum of the character table of~$S_n$
\ts has a combinatorial interpretation.  Our results prove a positivity
conjecture of Pak--Panova and disprove a conjecture of Pak.
The proofs are based on the \emph{effective subtraction} \ts 
of Pak--Robichaux (2025).  
\end{abstract}
\maketitle

\vskip-1.5cm

\section{Introduction}\label{sec:introduction}

\subsection{What is a combinatorial interpretation?}
Famously, Kronecker coefficients are nonnegative integers 
with no known combinatorial interpretation.  The same applies 
to the row sums of the character table of the symmetric group~$S_n\ts.$
Finding a combinatorial interpretation for these two problems are 
some of the most important problems in algebraic combinatorics.  
Famously, they are Problems~10 and~12 in Stanley's list of 
positivity problems~\cite{Sta00}, and discussed at length 
by the first author in \cite{Pak}.  

In this paper we prove that there is a combinatorial 
interpretation for \emph{all} \ts row sums, thus completely resolving
the problem.  We use similar tools to give a combinatorial  
interpretation for \emph{almost all} \ts Kronecker coefficients.
We continue to believe that Kronecker coefficients \emph{do not} \ts
have a combinatorial interpretation in full generality, cf. 
\cite[Conj.~9.1]{Pak} and \cite{PanOPAC,PanCDM}.   

The combinatorial interpretations we give are slightly unusual, 
but not outrageously so.  They are somewhat technical to prove, 
even if the underlying idea is quite simple (see below).  What 
makes them \emph{highly unusual} \ts is that these proofs are 
asymptotic and give no new insights into the nature of these 
counting functions.  They are fundamentally based on signed 
combinatorial formulas and asymptotic behavior of its ingredients.  

Roughly, the objects we are counting are a union of certain tableaux 
and non-tableaux. This strange mixture is a byproduct of the 
\emph{effective subtraction} \ts introduced by Robichaux and the
first author in \cite[$\S$9.4]{PR25}, see below.  Note that each
tableaux and non-tableaux can be easily 
verified in polynomial time, making this counting formula in the 
complexity class~$\ts\SP$.  As the first author continues to 
advocate that \ts $\SP$ \ts is a formal definition of a  
``combinatorial interpretation'', which justifies our claim. 

Finally, a \emph{warning}:  the asymptotic nature
of these proofs essentially precludes any nice examples that
typically accompany new combinatorial interpretations.  
These are used both for the illustration and to explain 
the new combinatorial rule.   In our case, for small~$n$ 
the argument is reduced to a finite problem which is ignored
as it has a constant cost.\footnote{Preliminary AI assisted 
computations give the cutoff bound to be on the order of $\ts 10^{22}$.}

\smallskip

\subsection{Kronecker coefficients}
Let \ts $\mathcal P_n$ \ts be the set of partitions of~$n$,
and let \ts $p(n):=|\mathcal P_n|$.  
The \defn{uniform measure} on~$\mathcal P_n$ \ts assigns probability
\ts $1/p(n)$ \ts to each partition.

Denote by \ts $S^\lambda$ \ts the irreducible complex
$S_n$-module indexed by~$\lambda$, by \ts $\chi^\lambda$ \ts its
character, and by \ts $f^\lambda$ \ts its dimension.
For \ts $\lambda,\mu,\nu\vdash n$, the \defn{Kronecker coefficient}
\ts $g(\lambda,\mu,\nu)$ \ts is the multiplicity of~$S^\nu$ \ts in the tensor product 
\ts $S^\lambda\otimes S^\mu$.  Equivalently,
\begin{equation}\label{eq:inner}
 g(\lambda,\mu,\nu) \ := \ \langle\chi^\lambda\chi^\mu,\chi^\nu\rangle
 \ = \ \frac{1}{n!}\.\sum_{\sigma\in S_n}\.
 \chi^\lambda(\sigma)\.\chi^\mu(\sigma)\.\chi^\nu(\sigma)\ts,
\end{equation}
where we used the fact that the characters of~$S_n$ \ts are real.

\smallskip

\begin{theorem}\label{thm:main}
There are sets \ts $\mathcal V_n\subseteq\mathcal P_n$,
recognizable in polynomial time, and a function \ts $F\in\sharpP$
\ts such that
\[
 1-\frac{|\mathcal V_n|}{p(n)} \ = \ O(1/n)\ts,
 \qquad
 F(\lambda,\mu,\nu) \ = \ g(\lambda,\mu,\nu)
 \quad\text{for all } \ (\lambda,\mu,\nu)\in\mathcal V_n^3\ts.
\]
Moreover, \ts $g(\lambda,\mu,\nu)>0$ \ts for all such triples when
\ts $n$ \ts is sufficiently large.
\end{theorem}

\smallskip

Under \defn{Plancherel measure}, a partition \ts $\lambda\vdash n$
\ts has probability \ts $(f^\lambda)^2/n!$.  Following~\cite[Eq.~(1.1)]{Slo},
for each fixed~$A>0$ \ts let
\[
 \mathcal H_A(n) \ := \
 \bigl\{\,\lambda\vdash n \. : \. f^\lambda\ge\sqrt{n!}\,e^{-A\sqrt n}\,\bigr\}\ts.
\]
The second author proved in~\cite[Thm~1.1]{Slo} that
\. $g(\lambda,\mu,\nu)\sim f^\lambda\ts f^\mu\ts f^\nu/n!$ \. uniformly
on \ts $\mathcal H_A(n)^3$.  We give a counting rule for the exact values.

\smallskip

\begin{theorem}\label{thm:large-degree}
For each fixed \ts $A>0$ \ts there is a function \ts $F_A\in\sharpP$ \ts
such that
\[
 F_A(\lambda,\mu,\nu) \ = \ g(\lambda,\mu,\nu)
 \qquad\text{for all } \ (\lambda,\mu,\nu)\in\mathcal H_A(n)^3\ts.
\]
\end{theorem}

\smallskip

\begin{corollary}\label{cor:both-measures}
There is a single function \ts $F\in\sharpP$ \ts such that
\[
 \mathbb P\bigl\{\,F(\lambda,\mu,\nu)=g(\lambda,\mu,\nu)\,\bigr\}
 \ \longrightarrow \ 1 \qquad\text{as } \ n\to\infty
\]
when \ts $\lambda,\mu,\nu$ \ts are chosen independently from
\ts $\mathcal P_n$ \ts under either the uniform or Plancherel measure.
\end{corollary}

\smallskip

By the last assertion of Theorem~\ref{thm:main}, at most
\ts $O\big(\frac{1}{n} \.p(n)^3\big)$ \ts triples have vanishing Kronecker coefficient.
This proves the following conjecture.

\smallskip

\begin{corollary}[{\rm Pak--Panova,\ts \cite[Conj.~10.2]{PPconj}\ts}{}]\label{cor:pp}
For three independent uniform partitions \ts $\lambda,\mu,\nu$ \ts
of~$n$, we have
\.$\mathbb P\{\,g(\lambda,\mu,\nu)>0\,\}\to1$\. as \ts $n\to\infty$.
\end{corollary}

\smallskip

\subsection{Row sums}
For \ts $\lambda,\mu\vdash n$, we also write \ts $\chi^\lambda(\mu)$ \ts for
the common value of \ts $\chi^\lambda(\sigma)$ \ts on the conjugacy
class \ts $[\mu]\subseteq S_n$ \ts of cycle type~$\mu$.
Following~\cite[$\S$8.2]{Pak}, let
\begin{equation}\label{eq:row-sum}
 a_\lambda \ := \ \sum_{\mu\vdash n}\. \chi^\lambda(\mu)
\end{equation}
be the \defn{row sum} of the character corresponding to~$\lambda$.
For example, \ts $a_{(n)}=p(n)$, since the trivial character is one
on every class.

Let \ts $\rho_n$ \ts be the character of the conjugation action
of~$S_n$ \ts on its group algebra.  On each class \ts $[\mu]$ \ts
the value of \ts $\rho_n$ \ts is the order \ts $n!/|[\mu]|$ \ts of
the centralizer.  Thus each class contributes exactly once to
\ts $\langle\rho_n,\chi^\lambda\rangle$.  On the other hand,
the group algebra under conjugation is the direct sum of the
modules \ts $S^\mu\otimes(S^\mu)^*$, one for each~$\mu\vdash n$.
Since these modules have characters \ts $(\chi^\mu)^2$, we obtain
\begin{equation}\label{eq:kronrows}
 a_\lambda \ = \ \langle\rho_n,\chi^\lambda\rangle
 \ = \ \sum_{\mu\vdash n}\.g(\lambda,\mu,\mu) \ \ge \ 0\ts.
\end{equation}

\smallskip

\begin{theorem}\label{thm:row-sums}
The row sums \ts $\{a_\lambda\}$ \ts of the character tables
of~$S_n$ \ts are in~$\sharpP$.
\end{theorem}

\smallskip

This answers Stanley's
Problem~12 in the sense of~$\sharpP$
\ts and disproves the first author's conjecture~\cite[Conj.~8.3]{Pak}.  The corresponding question for
individual Kronecker coefficients remains open~\cite[Conj.~9.1]{Pak}.

\smallskip

\subsection{Earlier work}
Murnaghan~\cite{Mur38} began the systematic study of Kronecker
products.  For early attempts at a combinatorial rule, see
Lascoux~\cite{Las80} and Garsia--Remmel~\cite{GR85}.
We recall a few results from the surveys of
Panova~\cite{PanOPAC,PanCDM} and the first author~\cite[$\S\S$8--9]{Pak}.

Remmel~\cite{Rem89} treated the product of two hooks, and Remmel
and Whitehead~\cite{RW94} the case of two partitions with two rows each.
Blasiak~\cite{Bla17} gave a tableau rule when just one partition
is a hook \ts $(n-k,1^k)$, with no restriction on the other two.
See also Liu~\cite{Liu17} and Blasiak--Liu~\cite{BL18}.
For a two-row partition \ts $(n-k,k)$, Ballantine and
Orellana~\cite{BO06} gave a rule when another partition has first
row or first column of length at least \ts $2k-1$.
When the other two partitions are equal rectangles, one can count
marked trees~\cite{PanCDM,PPS}.  For near-rectangles and
multiplicity-free products, see~\cite{Tew15} and~\cite{BB17},
respectively.

A signed rule is known in general.  In complexity terms,
\ts $\{g(\lambda,\mu,\nu)\}\in\GapP$, where \ts $\GapP$ \ts is the class of differences of
two \ts $\sharpP$ \ts functions~\cite{BI08,PPcomplexity}.
Ikenmeyer, Mulmuley and Walter~\cite[$\S$3]{IMW17} gave a positive
rule for a family of triples by counting three-dimensional arrays
of zeros and ones with prescribed marginals.

For row sums, the conjugation argument goes back to
Solomon~\cite{Sol61} for arbitrary finite groups.  Frumkin~\cite{Fru86}
proved that \ts $a_\lambda>0$ \ts for every \ts $\lambda\vdash n$ \ts
when \ts $n\ge3$.  There is also a refinement.  Let \ts $a_{\lambda\mu}$
\ts denote the multiplicity of~$S^\lambda$ \ts in the conjugation
action on a single class~$[\mu]$.  Then
\.$a_\lambda=\sum_{\mu\vdash n}\ts a_{\lambda\mu}\ts$.
For \ts $\mu=(n)$, a theorem of Kra\'skiewicz and Weyman~\cite{KW01}
identifies \ts $a_{\lambda,(n)}$ \ts with the number of standard
Young tableaux of shape~$\lambda$ \ts whose major index is divisible
by~$n$.  The major index is the sum of the entries~$i$ \ts for
which \ts $i+1$ \ts lies in a lower row.  More generally, there is
a \ts $\sharpP$ \ts rule when~$\mu$ \ts has distinct parts 
\cite[Prop.~8.6]{Pak}.  Theorem~\ref{thm:row-sums} counts the sum
over all classes and leaves the refined problem open.

Ikenmeyer and Subramanian~\cite[Thms~1,\ts 2]{IS} placed both the
Kronecker coefficients and the row sums in the quantum counting
class \ts $\ComCla{\#BQP}$.

\smallskip

\subsection{Outline of the proofs} 
The proof is based on the \emph{effective subtraction}, which 
is the following simple idea that has not been employed until now.  
Suppose you have a counting formula \ts $f-g\in \GapP_{\ge 0}$,   
where $f,g\in \SP$.  Suppose also that $f=f'+h$ where $f' \in \SP$,
$h\in \FP$, and $h\ge g$.  Then \. $(f-g) = f'+ (h-g) \in \SP$.  

Now, consider the character formula~\eqref{eq:inner}.  The identity
contributes \ts $f^\lambda\ts f^\mu\ts f^\nu/n!$, which need
not be an integer.  Even for \ts $\lambda=\mu=\nu=(2,1)$,
the identity contributes \ts $4/3$ \ts and the two three-cycles
together contribute \ts $-1/3$.  A counting rule must account
for both the signs and the fractions.

We first sum over permutations all of whose cycles have length at
most three.  For large~$n$ \ts this sum is positive on the two
families in our theorems.  We group the remaining terms so that a
portion of the first sum suffices to cover all negative contributions.  To deal with the fractions
we compute the change in the floor of a running sum.  Doing
this along the rows and down the columns of an auxiliary matrix
leaves a correction of at most one per entry.  Section~\ref{sec:main-proof}
explains how to count the resulting nonnegative integers.

For the uniform measure we control the character values by comparing
the lengths of two diagonals at a time in a Young diagram
(Sections~\ref{sec:density} and~\ref{sec:estimates}).  We then group
the terms by arrays and compute the corrections
(Sections~\ref{sec:arrays} and~\ref{sec:verifier}).
For large degrees we group the terms by cycle lengths and use
the character estimates of~\cite{Slo} (Section~\ref{sec:large-degree}).

For row sums, the terms in~\eqref{eq:row-sum} are already integers,
but even a single character value can be hard to compute.
In Section~\ref{sec:row-sums} we split each character value by
inclusion--exclusion into terms we can compute individually.
We treat diagrams with a long first row or column separately.

\medskip

\section{Notation and preliminaries}\label{sec:standard}\label{sec:specialized}

\subsection{Basic notation}
We use \ts $\nn:=\{0,1,2,\ldots\}$ \ts and \ts
$[n]:=\{1,\ldots,n\}$.
We use \emph{unary encoding} for partitions in the input.  Formally,
we write each partition part~$k$ \ts in unary, as~$k$ \ts ones,
with separators between parts. For a fixed number of partitions of~$n$,
polynomial time means polynomially many bit operations in~$n$.

Following~\cite{Pak}, we say that a function $F:\{0,1\}^\ast \to \nn$ 
has a
\defn{combinatorial interpretation} if it belongs to~$\sharpP$.
Formally, \ts $F\in\sharpP$ \ts if there are a polynomial~$h$ \ts and a
polynomial-time predicate \ts $V(x,w)$ \ts such that
\[
 F(x) \ = \ \#\bigl\{\,w\in\{0,1\}^{h(|x|)} \. : \. V(x,w)=1\,\bigr\}\ts.
\]
We call each such string~$w$ \ts a \defn{witness}.

\subsection{Young diagrams}
We identify a partition \ts $\lambda\vdash n$ \ts with its Young
diagram, consisting of \ts $\lambda_i$ \ts left-justified boxes
in row~$i$.  We may append zeros to~$\lambda$ \ts without changing
\ts $\ell(\lambda)$.  The conjugate partition \ts $\lambda'$ \ts is
obtained by transposing the diagram.  Thus \ts $\lambda'_1=\ell(\lambda)$.
A box \ts $(i,j)\in\lambda$ \ts has \defn{content} \ts $j-i$ \ts and
\defn{hook length} \.$h_\lambda(i,j):=\lambda_i+\lambda'_j-i-j+1\ts$.

For \ts $\mu\subseteq\lambda$, let \ts $\lambda/\mu$ \ts denote the
skew diagram obtained by deleting~$\mu$ \ts from~$\lambda$.  A
\defn{standard Young tableau} of shape~$\lambda/\mu$ \ts is a filling
of its boxes with \ts $1,\ldots,|\lambda/\mu|$, each used once,
increasing along rows and down columns.  Write
\.$f^{\lambda/\mu}:=|\SYT(\lambda/\mu)|\ts$.
For \ts $\mu=\varnothing$, this agrees with our notation for
the dimension.  By the hook-length formula~\cite[Thm~2.3.21]{JK81},
\[
 f^\lambda \ = \ |\SYT(\lambda)|
 \ = \ n!\.\prod_{(i,j)\in\lambda}\. \frac{1}{h_\lambda(i,j)}\ts.
\]
In particular, \ts $f^\lambda$ \ts can be computed in polynomial time.

\smallskip

\subsection{Characters}
Write \ts $(n)_k:=n!/(n-k)!$ \ts
for \ts $0\le k\le n$.  Let \ts $\eta=(1^{m_1}2^{m_2}\cdots)\vdash n$,
where \ts $m_j=m_j(\eta)$ \ts is the number of parts equal to~$j$.
A permutation \ts $\sigma\in[\eta]$ \ts has \ts $m_j$ \ts cycles
of length~$j$.  Its \defn{support} is the set of letters it moves.
We have
\[
 k(\eta) \ := \ |\operatorname{supp}(\sigma)| \ = \ n-m_1\ts,
 \qquad |[\eta]| \ = \ \frac{n!}{z_\eta}\ts,
 \qquad z_\eta \ := \ \prod_{j\ge1}\. j^{m_j}\ts m_j!\ts.
\]
Denote the \defn{character ratio} by
\.$r_\lambda(\eta):=\chi^\lambda(\eta)/f^\lambda\ts$.
Thus \ts $r_\lambda(\sigma)=r_\lambda(\eta)$ \ts for \ts $\sigma\in[\eta]$.
We omit fixed points from the cycle type when the degree is clear.
For example, \ts $r_\lambda(3)$ \ts is the ratio at a single three-cycle.

A \defn{rim hook} (or \defn{border strip}) is an edge-connected skew diagram containing
no \ts $2\times2$ \ts square.  Its height is one less than the
number of rows it occupies.  The Murnaghan--Nakayama rule~\cite[Thm~2.4.7]{JK81}
expresses \ts $\chi^\lambda(\eta)$ \ts as a signed count of ways
to remove rim hooks of lengths \ts $\eta_1,\eta_2,\ldots$ \ts
in this order, leaving a Young diagram at every step.  A rim hook
of height~$j$ \ts contributes a factor~$(-1)^j$.  Stopping at~$\mu$
\ts instead of the empty diagram gives the skew character
\ts $\chi^{\lambda/\mu}(\eta)$, where now \ts $\eta\vdash|\lambda/\mu|$.
See~\cite[Ch.~I,\ts $\S$7]{Mac}.

\smallskip

\subsection{Short cycles}\label{sec:character-definitions}
Call a cycle \defn{short} if its length is at most three and
\defn{long} otherwise.  In~\eqref{eq:inner} the identity contributes
\[
 \gid \ := \ \frac{f^\lambda\ts f^\mu\ts f^\nu}{n!}\ts.
\]
Let \ts $S_n^{\le3}$ \ts consist of the permutations all of whose
cycles are short.  Their total contribution is
\begin{equation}\label{eq:short-character}
 \gshort \ := \ \frac{1}{n!}\.
 \sum_{\sigma\in S_n^{\le3}}\.
 \chi^\lambda(\sigma)\.\chi^\mu(\sigma)\.\chi^\nu(\sigma)\ts.
\end{equation}
There are only \ts $O(n^2)$ \ts possible cycle types in this sum,
one for each choice of the numbers of transpositions and three-cycles.
We explain in~$\S$\ref{sec:coefficient-computation} how to compute
the sum in polynomial time.

\smallskip

\subsection{The alternating array formula}\label{sec:array-definitions}
For a list of variables \ts $X=(x_1,\ldots,x_L)$ \ts and an exponent
vector~$\alpha$, write \ts $X^\alpha:=\prod_i\ts x_i^{\alpha_i}$.
Write \ts $[M]P$ \ts for the coefficient of the monomial~$M$
\ts in~$P$.  Put
\[
 p_j(X) \ := \ \sum_{i=1}^L \. x_i^j\ts,\qquad
 p_\eta(X) \ := \ \prod_{j\ge1}\. p_j(X)^{m_j(\eta)}\ts,\qquad
 \Delta(X) \ := \ \det\bigl(x_i^{L-j}\bigr)_{i,j=1}^L\ts.
\]
These are the power sums and the Vandermonde determinant.

The skew Schur polynomial \ts $s_{\lambda/\mu}(X)$ \ts enumerates
fillings of \ts $\lambda/\mu$ \ts by elements of~$[L]$ \ts which
increase weakly along rows and strictly down columns.  Each entry~$i$
\ts has weight~$x_i$.  We set \ts $s_{\lambda/\mu}=0$ \ts if
\ts $\mu\not\subseteq\lambda$, and write \ts $s_\lambda$ \ts when
\ts $\mu=\varnothing$. Let \ts $h_r:=s_{(r)}$ \ts for \ts $r>0$,
\ts $h_0:=1$ \ts and \ts $h_r:=0$ \ts for \ts $r<0$.
For \ts $m=|\lambda/\mu|$, the Frobenius expansion gives
\[
 s_{\lambda/\mu}(X) \ = \ \sum_{\eta\vdash m}\.
 \frac{\chi^{\lambda/\mu}(\eta)}{z_\eta}\. p_\eta(X)\ts,
\]
see~\cite[Ch.~I,\ts $\S$7]{Mac}.

Fix \ts $\lambda,\mu,\nu\vdash n$, put
\.$L:=\max\{\ell(\lambda),\ell(\mu),\ell(\nu)\}$\. and append zeros
to each partition to obtain~$L$ \ts parts.  Take three lists of
variables \ts $X,Y,Z$ \ts of length~$L$, called \defn{alphabets}.
Write
\[
 \rho \ := \ (L-1,\ldots,0)\ts,\qquad
 \mathbf x \ := \ (X,Y,Z)\ts,\qquad
 \Delta \ := \ \Delta(X)\.\Delta(Y)\.\Delta(Z)\ts.
\]
Consider the polynomial
\[
 P(X,Y,Z) \ := \ \Delta\.[v^n]\.
 \prod_{i,j,k\in[L]}\. (1-v\ts x_i\ts y_j\ts z_k)^{-1}\ts.
\]
Choosing the term \ts $(vx_i\ts y_j\ts z_k)^e$ \ts in a geometric
series amounts to placing~$e$ \ts in cell \ts $(i,j,k)$ \ts of a
three-dimensional array.  The exponents of \ts $x_i,y_j,z_k$
\ts record the three sets of marginal sums before multiplication by
\ts $\Delta$.  Expanding the three determinants gives
the formula of Pak and Panova~\cite[Eq.~(8)]{PPcomplexity}
\begin{equation}\label{eq:array-coefficient}
 g(\lambda,\mu,\nu) \ = \
 [\mathbf x^{(\lambda+\rho,\mu+\rho,\nu+\rho)}]\.P\ts.
\end{equation}
In Sections~\ref{sec:arrays} and~\ref{sec:large-degree} we expand
the same polynomial in two different ways.

\medskip

\section{Proofs of the Kronecker theorems}\label{sec:main-proof}

\subsection{From rational summands to witnesses}\label{sec:counting}
Fix \ts $\lambda,\mu,\nu\vdash n$.  We give the counting argument
common to Theorems~\ref{thm:main} and~\ref{thm:large-degree}.
In both proofs we write
\[
 g(\lambda,\mu,\nu) \ = \ \sum_I \. q_I\ts,
 \qquad q_0 \ = \ \gshort\ts.
\]
The index~$I$ \ts records how we group the long cycles.  Its size
\ts $t(I)$ \ts is their total length, so \ts $0\le t(I)\le n$,
and only~$I=0$ \ts has size zero.  The two proofs use different
index sets.  In either case, each index has a unique encoding of
polynomial length, and we can check its validity and compute its size in polynomial time.

The numbers \ts $q_I$ \ts are rational.  Taking their floors separately
can change the sum, even though the sum is an integer.  We will prove
in Sections~\ref{sec:verifier} and~\ref{sec:large-degree} that
\begin{equation}\label{eq:rounding}
 g(\lambda,\mu,\nu) \ = \ \sum_I \. \lfloor q_I\rfloor
 \ + \ \sum_I \.\sum_{i=1}^m \. \varepsilon_{i,I}\ts,
 \qquad \varepsilon_{i,I}\in\{-1,0,1\}\ts.
\end{equation}
Here \ts $m=(4n+1)^{3L}$, where \ts $L=\max\{\ell(\lambda),\ell(\mu),\ell(\nu)\}$.
Although the sums can be very long, we can compute any one term
in polynomial time.

Adding one to each
correction makes it nonnegative and costs~$m$ \ts for each~$I$.
We take these amounts, as well as enough to cover the negative
floors, out of \ts $\lfloor q_0\rfloor$.

\smallskip

\begin{lemma}\label{lem:transfer}
Suppose~\eqref{eq:rounding} holds and we can compute \ts $q_I$,
\ts $\varepsilon_{i,I}$ \ts and \ts $N_t:=\#\{I:t(I)=t\}$ \ts
in polynomial time given their indices.  Let \ts $B\ge2$ \ts be an
integer computable in polynomial time.  There is a function in
\ts $\sharpP$ \ts which equals \ts $g(\lambda,\mu,\nu)$ \ts on every
triple satisfying
\begin{equation}\label{eq:budget}
 \sum_{t=1}^n \. N_t\ts B^{-t} \ \le \ \frac12\ts,\qquad
 q_0\ts B^{-n} \ \ge \ 4(m+1)\ts,\qquad
 |q_I| \ \le \ \tfrac12\ts q_0\ts B^{-t(I)}
 \quad\text{for } \ I\ne0\ts.
\end{equation}
On each such triple, \ts $g(\lambda,\mu,\nu)>0$.
\end{lemma}

\smallskip

\begin{proof}
Give every nonzero index of size~$t$ \ts the same integer
\ts $b_t:=\lfloor q_0\ts B^{-t}\rfloor$.  Charge the total to the
zero index by setting \.$b_0:=-\sum_{t=1}^n\ts N_t\ts b_t\ts$.
Then \ts $\sum_I\ts b_{t(I)}=0$, so~\eqref{eq:rounding} becomes
\begin{equation}\label{eq:witness-count}
 g(\lambda,\mu,\nu)
 \ = \ \sum_I \. \bigl(\lfloor q_I\rfloor+b_{t(I)}-m\bigr)
 \ + \ \sum_I \.\sum_{i=1}^m \. (1+\varepsilon_{i,I})\ts.
\end{equation}
For \ts $I=0$, the first two inequalities in~\eqref{eq:budget}
give \ts $-b_0\le q_0/2$ \ts and hence
\.$\lfloor q_0\rfloor+b_0-m>q_0/2-m-1>0\ts$.  For \ts $I\ne0$
\ts of size~$t$, the other two inequalities give
\[
 \lfloor q_I\rfloor+b_t-m
 \ > \ q_0\ts B^{-t}-|q_I|-m-2
 \ \ge \ \tfrac12\ts q_0\ts B^{-n}-m-2 \ > \ 0\ts.
\]
Each term of the second sum is \ts $0$, \ts $1$ \ts or~$2$.

A witness is a triple \ts $(I,i,j)$.  For \ts $i=0$ \ts take the
term indexed by~$I$ \ts in the first sum, and for \ts $1\le i\le m$
\ts take the term indexed by \ts $(I,i)$ \ts in the second.
If the selected term is~$v$, accept precisely when \ts $1\le j\le v$.
We compute \ts $b_0$ \ts from the~$n$ \ts numbers~$N_t$.
All fields have polynomial bit length.  Use fixed widths with
leading zeros and reject invalid encodings.

This defines a \ts $\sharpP$ \ts function on all triples.  We never
test~\eqref{eq:budget}.  If \ts $v\le0$, the corresponding pair
\ts $(I,i)$ \ts simply contributes no witnesses.
\end{proof}

\smallskip

In both applications the estimates hold for all sufficiently large
\ts $n$.  For the finitely many smaller sizes, we use a fixed table
of Kronecker coefficients and accept the integers from~$1$ \ts to
the indicated coefficient.

\smallskip

\subsection{The uniform measure}\label{sec:uniform-proof}\label{sec:promise-definitions}
For a partition \ts $\theta\vdash n$ \ts let \ts $d_j(\theta)$ \ts be
the length of diagonal~$j$, i.e., the number of boxes of content~$j$.
Fix two integers \ts $a<b$.  Put
\[
 P_{a,b}(\theta) \ := \
 \bigl\{\,\xi\vdash n \. : \.
 d_a(\xi)=d_a(\theta)\ts,\ d_b(\xi)=d_b(\theta)\,\bigr\}\ts,
 \qquad p_{a,b}(\theta) \ := \ |P_{a,b}(\theta)|\ts.
\]
We require that for \emph{every} pair of diagonals, at least a
fraction \ts $n^{-4}$ \ts of all partitions have the same two
lengths as~$\theta$.  Thus \ts $\mathcal V_0:=\{\varnothing\}$ \ts
and, for \ts $n\ge1$,
\begin{equation}\label{eq:family}
 \mathcal V_n \ := \ \left\{\,\theta\vdash n \. : \.
 p_{a,b}(\theta) \,\ge\, \frac{p(n)}{n^4}
 \quad\text{whenever } \ {-n}\le a<b\le n\,\right\}\ts.
\end{equation}
The reason for taking two diagonals is that their lengths determine
how many vertical steps the boundary takes between them.  We use
this observation in Section~\ref{sec:density} to prove the following
lemma and to estimate these numbers of steps on all intervals.

\smallskip

\begin{lemma}\label{lem:family}
Membership in \ts $\mathcal V_n$ \ts is decidable in polynomial time,
and \ts $1-|\mathcal V_n|/p(n)=O(1/n)$.  For \ts $\theta\in\mathcal V_n$
\ts we have \.$\max\{\theta_1,\ell(\theta)\}=O(\sqrt n\ts\log n)\ts$.
\end{lemma}

\smallskip

For the uniform measure we group long cycles according to the cells
of the array in~\eqref{eq:array-coefficient}.  The indices are
\[
 E \ = \ (E_c)_{c\in[L]^3}\ts,\qquad
 E_c\in\{0,4,5,\ldots\}\ts,\qquad
 t(E) \ := \ \sum_{c\in[L]^3}\. E_c \ \le \ n\ts.
\]
Here \ts $E_c$ \ts is the total length of the long cycles assigned
to cell~$c$.  We need two facts about this expansion.

\smallskip

\begin{lemma}\label{lem:rounding}
For \ts $I=E$, the expansion and the rounding identity
in~$\S$\ref{sec:counting} hold with \ts $q_E$ \ts and
\ts $\varepsilon_{i,E}$ \ts computable in polynomial time.
\end{lemma}

\smallskip

\begin{lemma}\label{lem:sparse-coefficients}
Uniformly on \ts $\mathcal V_n^3$, we have
\[
 q_0 \ \ge \ n^{(1/2-o(1))n}\ts,\qquad
 |q_E| \ \le \ q_0\ts n^{(-1/2+o(1))t(E)}
 \qquad\text{for } \ E\ne0\ts.
\]
\end{lemma}

\smallskip

Section~\ref{sec:arrays} constructs the expansion and proves
Lemma~\ref{lem:sparse-coefficients} using the character estimates
of Section~\ref{sec:estimates}.  Section~\ref{sec:verifier} completes
the proof of Lemma~\ref{lem:rounding}.

\smallskip

\begin{proof}[Proof of Theorem~\ref{thm:main}]
Fix \ts $(\lambda,\mu,\nu)\in\mathcal V_n^3$.  Each cell contains zero
or an integer at least four.  Hence
\[
 N_t \ = \ [z^t]\.(1+z^4+z^5+\ldots+z^n)^{L^3}
 \qquad\text{for } \ 0\le t\le n\ts.
\]
Multiplication through degree~$n$ \ts takes polynomial time, since
each coefficient is at most \ts $(n+1)^{L^3}$.

Choose \ts $B=\lceil n^{2/5}\rceil$.  The exponent lies strictly
between \ts $3/8$ \ts and \ts $1/2$.  The lower bound on the
exponent ensures that \ts $L^3/B^4$ \ts tends to zero.  Indeed, Lemma~\ref{lem:family} gives
\ts $L^3=O(n^{3/2}\log^3 n)$, so
\[
 \sum_{t=1}^n \. N_t\ts B^{-t}
 \ \le \ \left(1+\frac{B^{-4}}{1-1/B}\right)^{L^3}-1
 \ = \ o(1)\ts.
\]
Also \ts $m=(4n+1)^{3L}=n^{o(n)}$.  Since \ts $2/5<1/2$,
Lemma~\ref{lem:sparse-coefficients} gives
\[
 q_0\ts B^{-n} \ \ge \ n^{(1/10-o(1))n}\ts,\qquad
 \frac{|q_E|}{q_0\ts B^{-t(E)}}
 \ \le \ n^{(-1/10+o(1))t(E)} \ = \ o(1)
 \quad\text{for } \ E\ne0\ts.
\]
Thus~\eqref{eq:budget} holds for large~$n$.  Lemma~\ref{lem:transfer}
gives both the counting rule and strict positivity.  The density
and recognition assertions follow from Lemma~\ref{lem:family}.
\end{proof}

\smallskip

\subsection{Partitions of large degree}\label{sec:plancherel-proof}
We now group the long cycles by length.  Let \ts $\mathcal L_t$ \ts
be the set of partitions of~$t$ \ts with all parts at least four.
To compute a term of the expansion we use inclusion--exclusion
in each of the alphabets \ts $X,Y,Z$.  This gives the indices
\[
 h \ = \ (\omega,B_X,B_Y,B_Z)\ts,\qquad
 \omega\in\mathcal L_t\ts,\quad 0\le t\le n\ts,\qquad
 B_X,B_Y,B_Z\subseteq[\ell(\omega)]\ts.
\]
We call~$h$ \ts a \defn{marked partition} of size \ts $t(h):=|\omega|$.
Equal parts retain their positions in~$\omega$.  Thus each part
gets three independent bits, recording membership in the three sets.
The empty partition gives the index~$0$.

\smallskip

\begin{lemma}\label{lem:long-rounding}
For \ts $I=h$, the expansion and the rounding identity
in~$\S$\ref{sec:counting} hold with \ts $q_h$ \ts and
\ts $\varepsilon_{i,h}$ \ts computable in polynomial time.
\end{lemma}

\smallskip

\begin{lemma}\label{lem:large-degree}
Fix \ts $A>0$.  Uniformly on \ts $\mathcal H_A(n)^3$, we have
\[
 q_0 \ \sim \ \gid\ts,\qquad
 |q_h| \ \le \ O_A(n^{-1/2})\.8^{-t(h)}\.\gid
 \quad\text{for } \ h\ne0\ts.
\]
\end{lemma}

\smallskip

We prove both lemmas in Section~\ref{sec:large-degree}.

\smallskip

\begin{proof}[Proof of Theorem~\ref{thm:large-degree}]
A partition of~$t$ \ts in~$\mathcal L_t$ \ts has at most~$t/4$ \ts
parts, with eight ways to mark each part.  Thus
\begin{equation}\label{eq:long-count}
 N_t \ = \ [z^t]\.\prod_{j=4}^n \. (1-8z^j)^{-1}
 \ \le \ p(t)\ts 8^{t/4} \ \le \ 4^t
 \qquad\text{for } \ 0\le t\le n\ts.
\end{equation}
Again we compute all~$N_t$ \ts by multiplying through degree~$n$.
Taking \ts $B=8$ \ts gives
\.$\sum_{t=1}^n\ts N_t\ts B^{-t}\le\sum_{t\ge4}\ts 2^{-t}=1/8\ts$.

On \ts $\mathcal H_A(n)^3$, we have \ts $L=O_A(\sqrt n)$ \ts
by~\cite[Lemma~3.1]{Slo}, so \ts $m=n^{o(n)}$.
The degree condition gives
\.$\gid\ge\sqrt{n!}\,e^{-3A\sqrt n}\ts$.
By Lemma~\ref{lem:large-degree}, \ts $q_0\ts 8^{-n}/m\to\infty$
\ts and \.$|q_h|=o(q_0\ts 8^{-t(h)})$\. uniformly for \ts $h\ne0$.
This verifies~\eqref{eq:budget}.  Lemma~\ref{lem:transfer} gives
the desired counting rule without having to test membership
in \ts $\mathcal H_A(n)$.
\end{proof}

\medskip

\section{Two diagonals and the boundary}\label{sec:density}

\subsection{Counting the exceptions}
We first prove the density assertion of Lemma~\ref{lem:family}.
A diagonal of length~$r$ \ts ends in a box with both coordinates
at least~$r$.  Thus the diagram contains an \ts $r\times r$ \ts
square and \ts $r\le\sqrt n$.

For fixed \ts $a<b$, group the partitions of~$n$ \ts according to
the pair \ts $(d_a,d_b)$.  There are at most
\ts $(\lfloor\sqrt n\rfloor+1)^2$ \ts classes.  By~\eqref{eq:family}
we discard only classes of size less than~$p(n)/n^4$.
Summing over all pairs gives
\[
 \frac{|\mathcal P_n\setminus\mathcal V_n|}{p(n)}
 \ \le \ \binom{2n+1}{2}\.\frac{(\lfloor\sqrt n\rfloor+1)^2}{n^4}
 \ = \ O(1/n)\ts.
\]

\smallskip

\subsection{Reading the boundary}
Extend~$\theta$ \ts by zeros and mark the integers
\ts $\sigma_i:=\theta_i-i$, for \ts $i\ge1$, on the number line.
Reading from left to right traces the boundary of~$\theta$ \ts from
southwest to northeast, with a vertical step at each mark and
a horizontal step at each gap.  Let \ts $I_\theta(j)$ \ts be one
if~$j$ \ts is marked and zero otherwise.  Put
\[
 h_a(\theta) \ := \ \#\{i:\sigma_i\ge a\}
 \ = \ \max\{-a,0\}+d_a(\theta)\ts.
\]
Indeed, the first \ts $\max\{-a,0\}$ \ts rows satisfy
\ts $\theta_i\ge i+a$ \ts automatically.  In every later row this
inequality says that the box \ts $(i,i+a)$ \ts is present.  Thus
\begin{equation}\label{eq:interval}
 \sum_{a\le j<b} \. I_\theta(j) \ = \ h_a(\theta)-h_b(\theta)\ts.
\end{equation}

This description also gives a direct way to compute
\ts $p_{a,b}(\theta)$.  A partition \ts $\xi\vdash n$ \ts has
exactly~$n$ \ts marks in \ts $[-n,n)$, at
\ts $\xi_1-1>\ldots>\xi_n-n$.  Scan the positions from \ts $n-1$ \ts
down to \ts $-n$.  At each step keep a table indexed by the number
\ts $i$ \ts of marks already chosen and the sum~$s$ \ts of the
corresponding parts.  Start with a single choice at \ts $(0,0)$.
At position~$j$ \ts a gap leaves the state unchanged, while a mark
gives the next part \ts $\xi_{i+1}=j+i+1$ \ts and sends
\[
 (i,s) \ \longmapsto \ (i+1,\ts s+j+i+1)\ts.
\]
Add the counts for choices reaching the same state.  Discard negative
parts and states with \ts $i>n$ \ts or \ts $s>n$.
The parts are automatically weakly decreasing, since consecutive
marks decrease by at least one.

When all positions \ts $j\ge c$ \ts have been processed, keep only
states with \ts $i=h_c(\theta)$, for \ts $c=b$ \ts and then \ts $c=a$.
These are exactly the two diagonal conditions.  The final count at
\ts $(n,n)$ \ts is \ts $p_{a,b}(\theta)$.  Omitting both tests gives
\ts $p(n)$.  There are \ts $O(n^2)$ \ts states at each position, and
no count exceeds \ts $2^{2n}$.  Thus testing~\eqref{eq:family} for all
pairs takes \ts $O(n^5)$ \ts arithmetic operations on $O(n)$-bit integers.

\smallskip

\subsection{The number of marks in an interval}
We compare the boundary with a random set of independent marks.
The probabilities below are chosen so that all partitions of~$n$
\ts have the same probability.  Independence will then let us use
Hoeffding's inequality on any interval.

Put \ts $c:=\pi/\sqrt6$ \ts and \ts $h:=c/\sqrt n$.  Let
\ts $X_j$ \ts be independent Bernoulli random variables with means
\[
 \pi_j \ := \ \frac{1}{1+e^{h(j+1/2)}}
 \qquad\text{for } \ {-n}\le j<n\ts.
\]
For \ts $j<-n$ \ts set \ts $X_j=\pi_j=1$, and for \ts $j\ge n$
\ts set \ts $X_j=\pi_j=0$.  Note that \ts $\pi_{-j-1}=1-\pi_j$.

The empty diagram has marks at all negative integers.  To obtain
\ts $\xi\vdash n$, move its first~$n$ \ts marks from \ts $-i$ \ts
to \ts $\xi_i-i$.  Since the odds of a mark at~$j$ \ts are
\ts $e^{-h(j+1/2)}$, the ratio of the two configuration probabilities
is \ts $\prod_i\ts e^{-h\xi_i}=e^{-hn}$.  Pairing positions \ts $j$
\ts and \ts $-j-1$ \ts for the empty diagram now gives
\[
 \mathbb P\{X=I_\xi\} \ = \ e^{-hn}\.
 \prod_{j=0}^{n-1}\. (1+e^{-h(j+1/2)})^{-2}
 \ \ge \ e^{-2c\sqrt n}\ts.
\]
For the inequality, apply the midpoint bound to the convex function
\ts $\varphi(x)=\log(1+e^{-x})$.  Expanding the logarithm gives
\[
 h\.\sum_{j=0}^{n-1}\. \varphi\bigl(h(j+1/2)\bigr)
 \ \le \ \int_0^\infty \. \varphi(x)\,dx
 \ = \ \frac{\pi^2}{12} \ = \ \frac{c^2}{2}\ts.
\]
Thus the negative logarithm of the probability is at most
\ts $hn+c^2/h=2c\sqrt n$.

Fix \ts $\theta\in\mathcal V_n$ \ts and \ts $-n\le a<b\le n$.
Every \ts $\xi\in P_{a,b}(\theta)$ \ts has exactly as many marks in
\ts $[a,b)$ \ts as~$\theta$, by~\eqref{eq:interval}.
The corresponding events \ts $\{X=I_\xi\}$ \ts are disjoint.
By~\eqref{eq:family} and~\eqref{eq:HR},
\begin{equation}\label{eq:matching}
 \mathbb P\left\{\,\sum_{a\le j<b}\. X_j
        \,=\, \sum_{a\le j<b}\. I_\theta(j)\,\right\}
 \ \ge \ \frac{p(n)}{n^4}\.e^{-2c\sqrt n}
 \ \ge \ c_0\ts n^{-5}
\end{equation}
for an absolute constant \ts $c_0>0$.
By Hoeffding's inequality~\cite[Thm~2]{Hoe}, the probability of
a deviation exceeding \ts $2\sqrt{(b-a)\log n}$ \ts is at most
\ts $2n^{-8}$.  For large~$n$ \ts this is smaller than the probability
of the single value in~\eqref{eq:matching}.  Consequently,
\begin{equation}\label{eq:boundary}
 \left|\,\sum_{a\le j<b}\. \bigl(I_\theta(j)-\pi_j\bigr)\,\right|
 \ \le \ 2\sqrt{(b-a)\ts\log n}\ts.
\end{equation}
The same bound holds for arbitrary integers \ts $a<b$, since the
summands vanish outside \ts $[-n,n)$.

Finally, let \ts $T:=\lceil10\sqrt n\ts\log n\rceil$.
For \ts $j\ge T$, a mark at~$j$ \ts and a gap at~$-j-1$ \ts
each have probability \ts $\pi_j\le e^{-hT}=o(n^{-5})$.
By~\eqref{eq:matching} on intervals of length one, neither can occur
in~$\theta$.  The last mark is at \ts $\theta_1-1$ \ts and the first
gap at \ts $-\ell(\theta)$.  Hence \ts $\theta_1,\ell(\theta)\le T$,
which completes the proof of Lemma~\ref{lem:family}.

\smallskip

\subsection{Proof of Corollary~\ref{cor:both-measures}}\label{ss:proof-cor-both}
Fix \ts $A>\pi/\sqrt6$.  Use the rule of Theorem~\ref{thm:main}
on \ts $\mathcal V_n^3$ \ts and that of Theorem~\ref{thm:large-degree}
elsewhere.  The membership test takes polynomial time, and the
resulting rule is correct throughout
\.$\mathcal V_n^3\cup\mathcal H_A(n)^3\ts$.

Under the uniform measure the probability of missing
\ts $\mathcal V_n^3$ \ts is \ts $O(1/n)$.  Under Plancherel measure,
each partition outside \ts $\mathcal H_A(n)$ \ts has probability less
than \ts $e^{-2A\sqrt n}$.  The probability of missing
\ts $\mathcal H_A(n)^3$ \ts is thus at most
\.$3\ts p(n)\ts e^{-2A\sqrt n}=o(1)$\. by the Hardy--Ramanujan
formula~\cite{HR}
\begin{equation}\label{eq:HR}
 p(n) \ \sim \ \frac{1}{4\sqrt3\,n}\.\exp\!\big(\pi\sqrt{2n/3}\big)\ts,
\end{equation}
as desired.  \qed

\medskip

\section{Characters of subdiagrams}\label{sec:estimates}

We need to bound \ts $q_E$ \ts when \ts $E\ne0$.
As we show in~$\S$\ref{sec:array-bounds}, an array of size~$t$
\ts leads to a short-cycle sum on three diagrams obtained by deleting
\ts $t$ \ts boxes from each of \ts $\lambda,\mu,\nu$.  The smaller
diagrams need not lie in \ts $\mathcal V_{n-t}$.  Our bounds therefore
refer to the original diagrams.

Throughout this section fix \ts $\theta\in\mathcal V_n$ \ts and
\ts $\xi\subseteq\theta$ \ts with \ts $|\xi|=n-t$.  All estimates
are uniform in these choices.  We first compare their dimensions,
then their character values, and finally sum over the short cycles.

\smallskip

\subsection{Deleting boxes}
Recall that \.$T = \lceil10\sqrt n\ts\log n\rceil$\. bounds both
\ts $\theta_1$ \ts and \ts $\ell(\theta)$.  We use~\eqref{eq:boundary} to
compare the numbers of marks on either side of each row end.

\smallskip

\begin{lemma}\label{lem:dimension-ratios}
There is a sequence \.$D_n = n^{-1/2+o(1)}$\. such that
\[
 f^\xi \ \le \ D_n^t \. f^\theta\ts.
\]
\end{lemma}

\smallskip

\begin{proof}
Pad both partitions to \ts $\ell = 3T$ \ts rows.  In row~$i$, deleting
\ts $b_i \.:=\. \theta_i-\xi_i$ \ts boxes moves the mark
\ts $\sigma_i = \theta_i-i$ \ts to \ts $\sigma_i-b_i$.  Put
\ts $a_i \.:=\. \sigma_i+\ell$.
The Frobenius dimension formula~\cite[$\S$2.3]{JK81} gives
\[
 f^\theta \ = \ n!\.\frac{\prod_{i<j}\ts(a_i-a_j)}{\prod_i\ts a_i!}\ts.
\]
Replacing \ts $a_i$ \ts by \ts $a_i-b_i$ \ts and dividing gives
\begin{align*}
 (n)_t \. \frac{f^\xi}{f^\theta}
 \ &= \ \prod_i \. (a_i)_{b_i}
   \. \prod_{i<j}\. \left(1+\frac{b_j-b_i}{\sigma_i-\sigma_j}\right)\\
 &\le \ (4T)^t \. \exp\!\left(
     \sum_{i:b_i>0}\. b_i \. \sum_{\substack{1\le j\le\ell\\j\ne i}}\.
                      \frac{1}{\sigma_j-\sigma_i}\right)\ts.
\end{align*}
Here \ts $a_i<4T$ \ts and \ts $\sum_i\ts b_i=t$ \ts bound the first
product.  For the second we used \ts $1+x\le e^x$ \ts and collected
the coefficient of each~$b_i$.

Fix \ts $i$ \ts with \ts $b_i>0$ \ts and let \ts $z = \sigma_i$, so \ts $-T \le z<T$.
Pair the positions at equal distances to the right and left of~$z$.  All marks to the right lie within distance \ts $2T$, and
padding to \ts $3T$ \ts rows includes every mark that far to the left.  The remaining
terms are negative, so the inner sum is at most
\[
 \sum_{j=1}^{2T}\. \frac{I_\theta(z+j)-I_\theta(z-j)}{j}\ts.
\]
Put \.$S_m \.:=\. \sum_{j=1}^m\ts (I_\theta(z+j)-I_\theta(z-j))\ts$.
Since \ts $\pi_{z+j} \le \pi_{z-j}$ \ts for \ts $j \ge 1$, the expected number
of marks on the right is no larger than on the left.  Applying~\eqref{eq:boundary} on each side of~$z$ \ts gives
\ts $S_m \le 4\sqrt{m\log n}$.  By summation by parts,
\[
 \sum_{j=1}^{2T}\. \frac{I_\theta(z+j)-I_\theta(z-j)}{j}
 \,=\, \frac{S_{2T}}{2T} \,+\, \sum_{j=1}^{2T-1}\. \frac{S_j}{j(j+1)}
 \,\le\, 4\sqrt{\log n}\.\left(1+\sum_{j\ge1}\. j^{-3/2}\right)\ts.
\]
Finally, \.$(n)_t \ge (n!)^{t/n} \ge (n/e)^t\ts$, by comparing geometric
means.  Thus we can take \.$D_n = (4eT/n)\ts\exp(C\sqrt{\log n})$\.
for a sufficiently large constant~$C$.
\end{proof}

\smallskip

\subsection{Transpositions and three-cycles}
There are at most \ts $n^k$ \ts permutations moving~$k$ \ts letters.
Since~\eqref{eq:short-character} contains three characters, we
seek a factor \ts $n^{-k/3}$ \ts from each.  We start with one
cycle. Let \ts $H:=n^{2/3}$.

\smallskip

\begin{lemma}\label{lem:one-cycle}
For \ts $t \le H$ \ts we have
\[
 n^{2/3}\.r_\xi(2) \ = \ o(1)\,, \qquad n\.r_\xi(3) \ = \ O(1)\ts.
\]
\end{lemma}

\smallskip

\begin{proof}
Let \.$M_j(\xi) \.:=\. \sum_{r\in\mathbb Z}\ts r^j\ts d_r(\xi)$\. be the sum of
the \ts $j$th powers of the contents.  For \ts $m = |\xi|$, the classical
content formulas~\cite[Eq.~(4.3)]{Slo} give
\[
 (m)_2 \. r_\xi(2) \ = \ 2M_1(\xi)\,, \qquad
 (m)_3 \. r_\xi(3) \ = \ 3\left(M_2(\xi)-\binom m2\right)\ts.
\]
Since each content has absolute value at most \ts $T$, deleting the
boxes changes \ts $M_1$ \ts by at most \.$HT = o(n^{4/3})$\. and~$M_2$ \ts by
at most \ts $HT^2 = o(n^2)$.  As \ts $m \sim n$, it suffices to prove
\.$M_1(\theta) = o(n^{4/3})$\. and \.$M_2(\theta) = O(n^2)\ts$.

For \ts $1 \le r \le T$, the diagonal lengths \ts $d_r(\theta)$ \ts and
\ts $d_{-r}(\theta)$ \ts count marks in \ts $[r,T)$ \ts and gaps in \ts $[-T,-r)$,
respectively, by~\eqref{eq:interval}.  The two counts have the same
mean since \.$\pi_j = 1-\pi_{-j-1}\ts$.  Thus~\eqref{eq:boundary} gives
\[
 d_{\pm r}(\theta) \ = \ \sum_{j=r}^{T-1}\. \pi_j \ + \ O(\sqrt{T\log n}\,)\ts.
\]
In \.$M_1(\theta) = \sum_{r = 1}^T\ts r(d_r(\theta)-d_{-r}(\theta))\ts$,
the main terms cancel, giving
\.$|M_1(\theta)| = O(T^{5/2}\sqrt{\log n}) = o(n^{4/3})\ts$.
For \ts $M_2$ \ts we add the two estimates and interchange the sums.  Since
\ts $\pi_j \le e^{-hj}$ \ts and \ts $h = \pi/\sqrt{6n}$,
\[
 M_2(\theta)
 \,\le\, 2\sum_{j\ge1}\. e^{-hj}\.\sum_{r=1}^j \. r^2
 \,+\, O(T^{7/2}\sqrt{\log n})
 \,=\, O(h^{-4})+o(n^2) \,=\, O(n^2)\ts.\qedhere
\]
\end{proof}

\smallskip

\subsection{Products of cycles}
Let \ts $\pi \in S_{n-t}$ \ts have type~$\eta$, support size \ts $k = k(\eta)$ \ts
and~$v$ \ts nontrivial cycles.  We give two bounds.  The first follows by removing
rim hooks.  For the second we average over a single random
transposition or three-cycle.

\smallskip

\begin{lemma}\label{lem:character-estimates}
For an absolute constant~$C$ \ts and all sufficiently large \ts $n$,
\begin{align}
 \frac{|\chi^\xi(\pi)|}{f^\theta}
 \ &\le \ D_n^{t+k}\. T^v\,, \label{eq:large}\\
 \frac{|\chi^\xi(\pi)|}{f^\theta}
 \ &\le \ D_n^t \. (C\ts n^{-1/3})^k
 \qquad\text{if } \ t+k\le H\ts. \label{eq:small}
\end{align}
Moreover, for fixed nonnegative integers \ts $a,b$ \ts and \ts $k = 2a+3b$,
\[
 n^{k/3}\. r_\theta(2^a3^b)
 \ = \ \bigl(n^{2/3}\.r_\theta(2)\bigr)^a \. \bigl(n\.r_\theta(3)\bigr)^b
 \ + \ o(1)\ts.
\]
\end{lemma}

\smallskip

\begin{proof}
Apply the Murnaghan--Nakayama rule to the \ts $v$ \ts nontrivial cycles.
Pad the current partition~$\omega$ \ts to~$T$ \ts rows.  Removing a
rim hook of prescribed length decreases one of the numbers
\ts $\omega_i+T-i$ \ts by that length and reorders the list~\cite[$\S$5.2]{Slo}.  Thus there are at most \ts $T$ \ts choices
at each step.  Each of the at most \ts $T^v$ \ts sequences ends
at a diagram \ts $\omega \subseteq \theta$ \ts
of size \ts $n-t-k$ \ts and contributes \ts $\pm f^\omega$.  This gives~\eqref{eq:large} by Lemma~\ref{lem:dimension-ratios}.

Now suppose \ts $t+k \le H$.  For a permutation~$\pi$ \ts moving
\ts $k$ \ts letters, put
\[
 R_\xi(\pi) \ := \ n^{k/3}\. \frac{\chi^\xi(\pi)}{D_n^t\ts f^\theta}\ts.
\]
To prove~\eqref{eq:small}, we show \.$|R_\xi(\pi)| \le C^k$\. by
induction on~$k$.  If every nontrivial cycle has length at least
four, then \ts $v \le k/4$ \ts and~\eqref{eq:large} suffices, since
\.$D_n\ts T^{1/4} = n^{-3/8+o(1)} \le n^{-1/3}\ts$.  This includes \ts $k = 0$.

Otherwise remove a cycle of length \ts $j=2$ \ts or~$3$ \ts from~$\pi$, leaving a permutation~$\sigma$ \ts moving \ts $k-j$ \ts letters.  Replace
the removed cycle by a uniformly random $j$-cycle~$\tau$ \ts in
\ts $S_{n-t}$.  By Schur's lemma its average action on \ts $S^\xi$ \ts is
\ts $r_\xi(j)$ \ts times the identity.  Taking traces after multiplication
by~$\sigma$ \ts gives
\.$\mathbb E\,\chi^\xi(\tau\sigma) = r_\xi(j)\ts\chi^\xi(\sigma)\ts$.

Let \ts $r$ \ts be the size of the intersection of the two supports
and \ts $f$ \ts the number of letters in their union fixed by
\ts $\tau\sigma$.  The product moves \ts $k-r-f$ \ts letters.
On \ts $A:=\{r>0\}$ \ts this is fewer than~$k$, so induction applies.
On \ts $A^c$ \ts the product has the same cycle type as~$\pi$.
Thus the trace identity becomes
\begin{equation}\label{eq:product}
 \mathbb P(A^c)\. R_\xi(\pi)
 \ = \ n^{j/3}\. r_\xi(j)\. R_\xi(\sigma)
 \ - \ \mathbb E\bigl[\,n^{(r+f)/3}\. R_\xi(\tau\sigma)\. \mathbf 1_A\,\bigr]\ts.
\end{equation}
The first term is \ts $O(C^{k-j})$ \ts by Lemma~\ref{lem:one-cycle} and
induction.  For the second, we claim that the probability of given
\ts $r \ge 1$ \ts and~$f$ \ts is \.$O(k^{r-f/2}n^{-r})\ts$.

To see this, sample \ts $\tau$ \ts as an ordered list of~$j$ \ts distinct
letters.  Specify the shared positions and those fixed by the product
in one of a bounded number of ways.  Each fixed letter is shared,
and~$\sigma$ \ts must send it to its predecessor in the list, read
cyclically.  Draw these \ts $f$ \ts arrows on the \ts $r$ \ts shared positions.
Each component is a directed path, an isolated vertex, or a
cycle.  The \ts $f$ \ts arrows reduce the number of components
from~$r$ \ts to \ts $r-f+c$, where~$c$ \ts is the number of cycles.
There are no loops, so \ts $c\le f/2$.
Choosing one letter from the support of~$\sigma$ \ts per component
determines all the others.  There are at most \ts $k^{r-f/2}$ \ts such
assignments to the shared positions, each with probability
\.$1/(n-t)_r = O(n^{-r})\ts$.

By induction, \.$|R_\xi(\tau\sigma)| \le C^{k-1}$\. on~$A$.  Thus
each pair \ts $r,f$ \ts contributes at most
\[
 O\!\left(C^{k-1}\ts k^{r-f/2}\ts n^{-r}\ts n^{(r+f)/3}\right)
 \ = \ O\!\left(C^{k-1}\. (k/H)^{r-f/2}\right)
 \ = \ O\!\left(C^{k-1}\ts k/H\right)\ts.
\]
Indeed \ts $r-f/2 \ge 1$, since \ts $f \le r$ \ts and \ts $r = 1$ \ts forces \ts $f = 0$.
There are only a bounded number of pairs, as \ts $r \le j \le 3$.
Also \.$\mathbb P(A) \le j(k-j)/(n-t) = o(1)$\. by the union bound.
Since \ts $k \le H$,~\eqref{eq:product} now gives
\.$|R_\xi(\pi)| \le C^k$\. for a sufficiently large absolute \ts $C$.

Finally, if \ts $t = 0$ \ts and~$k$ \ts is fixed, then \ts $k/H = o(1)$.
The expectation in~\eqref{eq:product} is therefore \ts $o(1)$, so
\[
 R_\theta(\pi) \ = \ n^{j/3}\. r_\theta(j)\. R_\theta(\sigma) \ + \ o(1)\ts.
\]
The factors \ts $n^{j/3}r_\theta(j)$ \ts are bounded by
Lemma~\ref{lem:one-cycle}.  Iterating over the \ts $a+b$ \ts cycles
and using \ts $R_\theta(\mathrm{id})=1$ \ts proves the last assertion.
\end{proof}

\smallskip

\subsection{Summing the short cycles}
We compare the short-cycle contribution on three subdiagrams with
the identity contribution on the original diagrams.  Write
\ts $A \asymp B$ \ts if \ts $A/B$ \ts lies between two positive constants.

\smallskip

\begin{lemma}\label{lem:short-cycles}
Uniformly for \.$(\lambda,\mu,\nu) \in \mathcal V_n^3\ts$,
\[
 \gshort \ \asymp \ \gid\ts.
\]
For \ts $\alpha \subseteq \lambda$, \ts $\beta \subseteq \mu$, \ts $\gamma \subseteq \nu$ \ts
of common size \ts $n-t$, we have
\[
 |g_{\le3}(\alpha,\beta,\gamma)|
 \ \le \ O(1)\. \gid \. \bigl(n^{-1/2+o(1)}\bigr)^t\ts.
\]
\end{lemma}

\smallskip

\begin{proof}
Group the terms in~\eqref{eq:short-character} by the numbers \ts $a,b$ \ts
of transpositions and three-cycles. Let \ts $\eta = 2^a3^b$ \ts and \ts $k = 2a+3b$.
For \ts $k \le n-t$ \ts there are \.$(n-t)_k/(2^a\ts 3^b\ts a!\ts b!)$\. permutations
of this type in \ts $S_{n-t}^{\le3}$.  Since \.$(n)_t\ts (n-t)_k = (n)_{t+k}\ts$,
their contribution to \.$g_{\le3}(\alpha,\beta,\gamma)/\gid$\. is
\[
 U_{a,b} \ := \ \frac{(n)_{t+k}}{2^a\ts 3^b\ts a!\ts b!}\.
 \frac{\chi^\alpha(\eta)}{f^\lambda}\.
 \frac{\chi^\beta(\eta)}{f^\mu}\.
 \frac{\chi^\gamma(\eta)}{f^\nu}\,,
\]
where we set \ts $U_{a,b} = 0$ \ts if \ts $t+k>n$.

Put \.$\delta \.:=\. n\ts D_n^3=n^{-1/2+o(1)}\ts$.  When \ts $t+k \le H$, the three
factors \ts $n^{-k/3}$ \ts in~\eqref{eq:small} cancel the \ts $n^k$ \ts in
\.$(n)_{t+k} \le n^t\ts n^k\ts$.  Thus for an absolute constant~$C_1$,
\[
 |U_{a,b}| \,\le\, \delta^t\. \frac{C_1^{a+b}}{a!\ts b!}\,, \qquad
 \sum_{t+2a+3b\le H}\. |U_{a,b}| \,\le\,
 \delta^t\.\left(\sum_{a\ge0}\. \frac{C_1^a}{a!}\right)^2
 \,=\, \delta^t\ts e^{2C_1}\ts.
\]

For \ts $t+k>H$, use~\eqref{eq:large} to obtain
\[
 |U_{a,b}| \,\le\, \delta^t\. \frac{\delta^{2a+3b}\ts T^{3(a+b)}}{a!\ts b!}
 \,\le\, \delta^t\. \frac{R^{a+b}}{a!\ts b!}\,,
 \qquad R \,:=\, \delta^2\ts T^3 \,=\, n^{1/2+o(1)}\ts.
\]
To sum this bound, multiply by \.$2^{t+2a+3b-H} \ge 1$\. and extend
the sum to all \ts $a,b \ge 0$.  Since \ts $R = o(H)$,
\[
 \sum_{t+2a+3b>H}\. |U_{a,b}|
 \,\le\, (2\delta)^t\,2^{-H}\. \sum_{a,b\ge0}\.
 \frac{(4R)^a\ts (8R)^b}{a!\ts b!}
 \,=\, (2\delta)^t\,2^{-H}\. e^{12R} \,=\, o\bigl((2\delta)^t\bigr)\ts.
\]
Together the two ranges give the bound for subdiagrams.

It remains to prove a lower bound when \ts $t=0$.
The only terms which can contribute in the limit have no
transpositions.  To see this, put
\.$u \.:=\. \bigl(n\ts r_\lambda(3)\bigr)\.\bigl(n\ts r_\mu(3)\bigr)\.\bigl(n\ts r_\nu(3)\bigr)\ts$.
By Lemmas~\ref{lem:one-cycle} and~\ref{lem:character-estimates},
for each fixed \ts $a,b$ \ts we have
\[
 U_{a,b} \ =
 \ \begin{cases}
 (u/3)^b/b!+o(1) \. & \text{if } \ a=0\ts,\\
 o(1) \. & \text{if } \ a>0\ts.
 \end{cases}
\]
Indeed, \ts $(n)_k \sim n^k$, and each transposition introduces
a factor tending to zero.  For \ts $k \le H$, the summable bound
\.$C_1^{a+b}/(a!b!)$\. lets us truncate the sum uniformly in~$n$.
Since \ts $u$ \ts is bounded, we can truncate the series for
\ts $\exp(u/3)$ \ts uniformly as well.  Comparing the finite sums
and using the tail estimate for \ts $k>H$ \ts gives
\[
 \frac{\gshort}{\gid} \ = \ \exp(u/3) \ + \ o(1) \ \asymp \ 1\ts.\qedhere
\]
\end{proof}

\medskip

\section{Arrays and subdiagrams}\label{sec:arrays}

Fix \ts $\lambda,\mu,\nu \vdash n$ \ts with \ts $n \ge 1$.
We first define the contributions \ts $q_E$ \ts and show how to compute
them.  We then identify each nonzero contribution with a short-cycle
sum on three subdiagrams.  This will give
Lemma~\ref{lem:sparse-coefficients}.  The rounding assertion of
Lemma~\ref{lem:rounding} is proved in Section~\ref{sec:verifier}.

\smallskip

\subsection{Grouping the long cycles by cell}\label{sec:cell-expansion}
For each cell \.$c = (i,j,k) \in [L]^3\ts$, let
\.$u_c := x_i\ts y_j\ts z_k\ts$.
We separate the short and long cycles by substituting \ts $z = vu_c$ \ts in
\begin{equation}\label{eq:split}
 \frac{1}{1-z} \ =
 \ \underbrace{\exp(z+z^2/2+z^3/3)}_{\mathcal A(z)} \.
 \underbrace{\exp\!\left(\sum_{j\ge4} \. z^j/j\right)}_{\mathcal B(z)}\ts.
\end{equation}
In the exponential expansion, a cycle type \ts $\eta \vdash e$ \ts
contributes \ts $z^e/z_\eta$.
Thus \ts $[z^e]\ts\mathcal A(z)$ \ts is the proportion of permutations
in~$S_e$ \ts whose cycles are all short, while
\.$\beta_e \.:=\. [z^e]\ts\mathcal B(z)$\. is the proportion whose cycles
are all long.  In particular, these coefficients lie in \ts $[0,1]$,
and their denominators divide \ts $e!$.

For each cell~$c$, choose the term \ts $\beta_{E_c}(vu_c)^{E_c}$ \ts
from \ts $\mathcal B(vu_c)$.
The entry \ts $E_c$ \ts records the total length of the long cycles
assigned to that cell.  Since \ts $\beta_0 = 1$ \ts and
\.$\beta_1 = \beta_2 = \beta_3 = 0\ts$, a contributing entry is zero or
at least four.  Extracting \ts $v^n$ \ts imposes
\.$\sum_c\ts E_c \le n\ts$.
These are exactly the arrays in~$\S$\ref{sec:uniform-proof}.
For each such array, put
\begin{equation}\label{eq:array-contributions}
 P_E \, := \, \Delta\.[v^n]\prod_c \.
     \bigl(\mathcal A(vu_c)\,\beta_{E_c}(vu_c)^{E_c}\bigr)\ts,
 \qquad q_E \, := \, [\mathbf x^{(\lambda+\rho,\mu+\rho,\nu+\rho)}]\.P_E\ts.
\end{equation}
We claim that
\begin{equation}\label{eq:cellsplit}
 P \ = \ \sum_E \. P_E\ts,\qquad g(\lambda,\mu,\nu) \ = \ \sum_E \. q_E\ts,\qquad q_0 \ = \ \gshort\ts.
\end{equation}
The first identity follows from~\eqref{eq:split}, and the second
from~\eqref{eq:array-coefficient}.
For the last identity, and for later use, note that
\[
 \prod_c \. \mathcal A(vu_c)
 \ = \ \exp\!\left(\sum_{j=1}^3 \. \frac{v^j}{j}\.p_j(X)\.p_j(Y)\.p_j(Z)\right)\ts,
\]
because \.$\sum_c\ts u_c^j = p_j(X)\.p_j(Y)\.p_j(Z)\ts$.
Write \.$u^E \.:=\. \prod_c\ts u_c^{E_c}$\. and
\.$\beta(E) \.:=\. \prod_c\ts \beta_{E_c}\ts$.
The chosen long cycles use \ts $t(E)$ \ts powers of~$v$, so
\begin{equation}\label{eq:short-poly}
 P_E \ = \ \beta(E)\,u^E\.\Delta\.
 \sum_{\substack{\eta\vdash n-t(E)\\\text{all parts of }\eta\le3}} \.
 \frac{p_\eta(X)\.p_\eta(Y)\.p_\eta(Z)}{z_\eta}\ts.
\end{equation}
For \ts $\theta,\eta \vdash m$ \ts with \ts $\ell(\theta) \le L$,
the Frobenius character formula gives
\begin{equation}\label{eq:frobenius}
 [X^{\theta+\rho}]\.\Delta(X)\.p_\eta(X) \ = \ \chi^\theta(\eta)\ts.
\end{equation}
Indeed, expand \ts $p_\eta=\sum_{\xi\vdash m}\ts\chi^\xi(\eta)\ts s_\xi$
\ts by character orthogonality.  After multiplication by \ts $\Delta(X)$,
the alternant for \ts $s_\xi$ \ts contains \ts $X^{\theta+\rho}$ \ts only
when \ts $\xi=\theta$, and then with coefficient one.
This is the determinantal character formula of~\cite[Thm~2.3.15]{JK81}
in coefficient form.  Taking \ts $E=0$ \ts in~\eqref{eq:short-poly}
and applying~\eqref{eq:frobenius} in the three alphabets gives
\[
 q_0 \ = \ \sum_{\substack{\eta\vdash n\\\text{all parts of }\eta\le3}} \.
 \frac{\chi^\lambda(\eta)\.\chi^\mu(\eta)\.\chi^\nu(\eta)}{z_\eta}
 \ = \ \gshort\ts,
\]
as claimed.  The last equality is~\eqref{eq:short-character}, grouped
by cycle type.

\smallskip

\subsection{Computing a coefficient}\label{sec:coefficient-computation}
Fix an array~$E$ \ts of size \ts $t = t(E)$.
For each variable in~$P_E$ \ts we either extract its target power
or substitute \ts $z^r$, with \ts $0\le r\le4n$.
We show that any choice of these operations takes polynomial time.
Extracting all the target powers gives~$q_E$.  We need the other
choices in Section~\ref{sec:verifier}.

There are \ts $O(n^2)$ \ts short cycle types
\.$\eta = (1^{m_1}2^{m_2}3^{m_3})$\. in~\eqref{eq:short-poly}.
Fix one such type.  Its three alphabets can be treated separately.
For~$X$, let \.$\gamma_i \.:=\. \sum_{j,k}\ts E_{ijk}$\. and put
\.$\Phi(x) \.:=\. \exp(w_1x+w_2x^2+w_3x^3)\ts$.
Then
\[
 X^\gamma\.\Delta(X)\.p_\eta(X)
 \ = \ m_1!\,m_2!\,m_3!\,[w_1^{m_1}w_2^{m_2}w_3^{m_3}]\.
 \det\!\bigl(x_i^{L-j+\gamma_i}\.\Phi(x_i)\bigr)_{i,j=1}^L\ts.
\]
Indeed, taking \ts $x_i^{\gamma_i}\ts\Phi(x_i)$ \ts out of row~$i$ \ts
leaves \ts $\Delta(X)$, and
\.$\prod_i\ts\Phi(x_i) = \exp\bigl(\sum_{j=1}^3\ts w_j\ts p_j(X)\bigr)\ts$.
The coefficient in \ts $w_1,w_2,w_3$ \ts then gives \ts $p_\eta(X)$
with the indicated factorials.

The variable \ts $x_i$ \ts occurs only in row~$i$.
By multilinearity, we may therefore apply
\.$[x_i^{\lambda_i+L-i}]$\. to that row, or substitute \ts $x_i = z^r$,
before taking the determinant.  After extracting the prescribed
powers of \ts $w_1,w_2,w_3$, do the same for~$Y$ \ts and~$Z$.
Multiply the three answers by \ts $\beta(E)/z_\eta$ \ts and sum over
\ts $\eta$.

Here is an exact polynomial-time implementation.
Since \.$m_1+2m_2+3m_3 = n-t\ts$, terms of \ts $\Phi(x)$ \ts with
$x$-degree greater than \ts $n-t$ \ts cannot contribute.
After this truncation, multiplying each row by \ts $n!$ \ts clears
its denominators.  Each exponent of~$x_i$ \ts is at most
\.$\gamma_i+L-1+n-t \le 2n\ts$.
Consequently, the determinant has degree at most \ts $nL$ \ts in
each of \ts $w_1,w_2,w_3$, and at most \ts $8n^2L$ \ts in~$z$.
Evaluate it on an integer grid with one more point than the degree
bound in each of these four variables, and interpolate.
The grid has polynomial size.  The entries have polynomial bit
length, and so do the evaluated determinants by Hadamard's
inequality.  Interpolation and division by \ts $(n!)^L$ \ts therefore
take polynomial time.

Finally, differentiating \ts $\mathcal B(z)$ \ts in~\eqref{eq:split} gives
\[
 \beta_0 \ = \ 1\ts,\qquad e\beta_e \ = \ \sum_{j=4}^e \. \beta_{e-j}
 \quad\text{for each } \ e\ge1\ts.
\]
This recurrence computes \ts $\beta_0,\ldots,\beta_n$ \ts in polynomial
time, with exact rational arithmetic.  Thus the entire computation,
including that of~$q_E$, has polynomial running time and bit length.

\smallskip

\subsection{Bounds for the contributions}\label{sec:array-bounds}
\begin{proof}[Proof of Lemma~\ref{lem:sparse-coefficients}]
Fix an array~$E$ \ts of size \ts $t = t(E)$.
The factor \ts $u^E$ \ts in~\eqref{eq:short-poly} lowers the target
exponents.  In the alphabet~$X$, the exponents to be extracted
from \ts $\Delta(X)p_\eta(X)$ \ts are
\[
 \lambda_i+L-i \ - \ \sum_{j,k} \. E_{ijk}
 \qquad\text{for each }1\le i\le L\ts.
\]
The corresponding lists for~$Y$ \ts and~$Z$ \ts use the sums over
\ts $i,k$ \ts and \ts $i,j$.
If an exponent is negative, the coefficient is zero.
If two exponents in one list agree, exchanging those variables
fixes the target monomial and negates the alternating polynomial.
Again \ts $q_E=0$.

Otherwise, sort each list in decreasing order and subtract
\ts $\rho$.
A strictly decreasing list of nonnegative integers becomes a
partition after this subtraction.  Its size is \ts $n-t$.
Moreover, lowering entries cannot increase the \ts $i$th largest
entry, so the resulting partitions satisfy
\.$\lambda_E \subseteq \lambda\ts$, \.$\mu_E \subseteq \mu$\. and
\.$\nu_E \subseteq \nu\ts$.
Alternation accounts for the sorting signs, and~\eqref{eq:frobenius}
now gives
\[
 q_E \ = \ s_E\,\beta(E)\,g_{\le3}(\lambda_E,\mu_E,\nu_E)\ts,
\]
where \ts $s_E \in \{-1,1\}$ \ts is the product of the three signs.
When \ts $t=n$, all three partitions are empty and the short-cycle
sum is one.

Suppose \.$(\lambda,\mu,\nu) \in \mathcal V_n^3\ts$.
Since \ts $0 \le \beta(E) \le 1$, Lemma~\ref{lem:short-cycles} yields
\[
 q_0 \ \asymp \ \gid\ts,\qquad
 |q_E| \ \le \ q_0\,n^{(-1/2+o(1))t}\quad\text{for each }E\ne0\ts.
\]
The fixed multiplicative constant is absorbed into the \ts $o(1)$ \ts
in the exponent, since \ts $t \ge 4$ \ts when \ts $E \ne 0$.
To bound \ts $q_0$ \ts from below, apply
Lemma~\ref{lem:dimension-ratios} with \ts $\xi = \varnothing$.
It gives \ts $f^\theta \ge D_n^{-n}$ \ts for every
\ts $\theta \in \mathcal V_n$, where \ts $D_n = n^{-1/2+o(1)}$.
Hence \.$\gid \ge D_n^{-3n}/n! \ge n^{(1/2-o(1))n}\ts$.
Together with \ts $q_0 \asymp \gid$, this proves the lemma.
\end{proof}

\medskip

\section{Rounding by rows and columns}\label{sec:verifier}

\subsection{Rounding a matrix}
We recover the sum of the fractional parts of the \ts $q_E$ \ts
by realizing these numbers as the column sums of a rational matrix~$M$.
The matrix will have \ts $m$ \ts rows and satisfy the following conditions.
\begin{enumerate}
\item Every row sum is an integer, and column~$E$ \ts sums to~$q_E$.
\item Given \ts $i,E$, we can compute \ts $M_{i,E}$ \ts and the sums of
all preceding entries in its row and column in polynomial time.
\end{enumerate}
Fix orders on the rows and columns.
For a list \ts $x_1,\ldots,x_k$, its \defn{running totals} are
\ts $s_0 := 0$ \ts and \.$s_j := \sum_{h=1}^j\ts x_h\ts$.
Adding \ts $x$ \ts changes the floor of a total~$s$ \ts by
\[
 D_x(s) \ := \ \lfloor s+x\rfloor \, - \, \lfloor s\rfloor
 \ \in \ \{\lfloor x\rfloor,\lfloor x\rfloor+1\}\ts.
\]
The second value occurs precisely when the fractional parts of
\ts $s$ \ts and~$x$ \ts sum to at least one.
This rule applies to negative entries as well.
Along a complete list, these changes telescope to
\.$\sum_{j=1}^k\ts D_{x_j}(s_{j-1}) = \lfloor s_k\rfloor\ts$.

For the entry \ts $x = M_{i,E}$, let \ts $R_{i,E}$ \ts and~$C_{i,E}$ \ts
be the totals strictly before it in its row and column.
Set
\[
 R_{i,E}\, := \,\sum_{E'<E}\,M_{i,E'}\ts,\qquad
 C_{i,E}\, := \,\sum_{i'<i}\,M_{i',E}\ts,\qquad
 \varepsilon_{i,E}\, := \,D_x(R_{i,E})-D_x(C_{i,E})\ts.
\]
The two increments differ only in whether the fractional parts
produce a carry.  Thus \ts $\varepsilon_{i,E}$ \ts is \ts $1$ \ts if only
the row produces a carry, \ts $-1$ \ts if only the column does, and
\ts $0$ \ts otherwise.  Condition~(ii) makes this rule computable in
polynomial time.
Summing the row increments and the column increments separately gives
\[
 \sum_{i,E} \. \varepsilon_{i,E}
 \ = \ \sum_i \. \left\lfloor\sum_E \. M_{i,E}\right\rfloor
   \ - \ \sum_E \. \left\lfloor\sum_i \. M_{i,E}\right\rfloor
 \ = \ g(\lambda,\mu,\nu) \ - \ \sum_E \. \lfloor q_E\rfloor\ts.
\]
The last equality uses condition~(i) and~\eqref{eq:cellsplit}.
Rearranging gives the rounding identity~\eqref{eq:rounding}.

\smallskip

\subsection{Extracting a coefficient by specialization}
We now construct~$M$.
The polynomial \ts $P$ \ts has integer coefficients, although the
summands \ts $P_E$ \ts need not.
In each row, we apply the same linear operation to every \ts $P_E$.
This operation sends integer polynomials to integers, so the row
sum is an integer.
The operations are chosen so that their sum extracts the target
coefficient, giving the required column sums.

Write \ts $d := 3L$ \ts and
\.$\boldsymbol\kappa := (\lambda+\rho,\mu+\rho,\nu+\rho)\ts$.
For every monomial \ts $\mathbf x^{\boldsymbol\alpha}$ \ts in~$P_E$,
all coordinates of \ts $\boldsymbol\alpha$ \ts and~$\boldsymbol\kappa$ \ts
lie in \ts $[0,2n]$.  Indeed, before multiplication by~$\Delta$
\ts the polynomial has degree
\ts $n$ \ts in each alphabet, and a Vandermonde adds at most
\ts $L-1 \le n-1$ \ts to any exponent.
To distinguish the target exponent in one coordinate, put
\[
 W(y) \ := \ \prod_{j=1}^{2n} \. (y-z^j)\.(1-yz^j)
       \ = \ \sum_{a=0}^{4n} \. w_a(z)\,y^a\ts.
\]
Each \ts $w_a(z)$ \ts is an integer polynomial.
For every nonzero integer \ts $b$ \ts with \ts $|b| \le 2n$, one factor
of \ts $W(z^b)$ \ts vanishes.  On the other hand,
\.$W(1) = \prod_{j=1}^{2n}\ts(1-z^j)^2$\. has constant term one.

Index the rows by
\.$r = (r_1,\ldots,r_d) \in \{0,\ldots,4n\}^d\ts$,
and define
\begin{equation}\label{eq:matrix}
 M_{r,E} \ := \ [z^{r\cdot\boldsymbol\kappa}]\.
 P_E(z^{r_1},\ldots,z^{r_d})\.\prod_{i=1}^d \. w_{r_i}(z)\ts.
\end{equation}
There are \ts $m = (4n+1)^{3L}$ \ts rows.
Summing over \ts $E$ \ts replaces \ts $P_E$ \ts by the integer polynomial
\ts $P$, proving that each row sum is an integer.

To compute a column sum, consider one monomial
\ts $\mathbf x^{\boldsymbol\alpha}$ \ts of~$P_E$.
Its coefficient is multiplied by the weight
\[
 [z^0]\.\sum_r \. z^{r\cdot(\boldsymbol\alpha-\boldsymbol\kappa)}\.
               \prod_{i=1}^d \. w_{r_i}(z)
 \ = \ [z^0]\.\prod_{i=1}^d \. W(z^{\alpha_i-\kappa_i})\ts.
\]
If \ts $\boldsymbol\alpha \ne \boldsymbol\kappa$, at least one factor
is zero.  If \ts $\boldsymbol\alpha = \boldsymbol\kappa$, the product is
\ts $W(1)^d$, whose constant term is one.
Thus summing the entries in column~$E$ \ts extracts exactly~$q_E$.
This proves condition~(i).
The same construction works for any decomposition of~$P$ \ts whose
summands satisfy the same exponent bound.  We use it again in
Section~\ref{sec:large-degree}.

\smallskip

\subsection{Computing the running totals}
Order the rows lexicographically by \ts $r$.
Row~$i$ \ts is the vector of \ts $d$ \ts base-\ts $(4n+1)$ \ts digits of
\ts $i-1$, including leading zeros.
Order the arrays lexicographically, with the cells themselves in
lexicographic order and their possible entries ordered as
\ts $0,4,5,\ldots,n$.

A preceding index agrees with the given index up to its first
different position, where it has a smaller entry.
Once we fix the position and the smaller value, the later entries are
free, subject to validity of the whole index.
This partitions the preceding indices into at most \ts $d(4n+1)$
\ts groups in a column and \ts $L^3(n+1)$ \ts groups in a row.
It therefore suffices to sum over all completions of a prescribed
initial segment.  Prescribing every entry also computes a single
matrix entry.

\smallskip
\noindent\emph{Along a row.}
Fix \ts $r$ \ts and fix the entries of~$E$ \ts on an initial segment~$I$
of cells.
At a free cell, summing \ts $\beta_{E_c}(vu_c)^{E_c}$ \ts restores
\ts $\mathcal B(vu_c)$.  Multiplying by \ts $\mathcal A(vu_c)$ \ts then
gives \ts $(1-vu_c)^{-1}$.
Thus the sum over all completions is obtained by replacing
\ts $P_E$ \ts in~\eqref{eq:matrix} with
\[
 \Delta\.[v^n]\prod_{c\in I} \.
   \bigl(\mathcal A(vu_c)\,\beta_{E_c}(vu_c)^{E_c}\bigr)\.
   \prod_{c\notin I} \.(1-vu_c)^{-1}\ts.
\]
The coefficient \ts $[v^n]$ \ts enforces the size restriction,
including the case when the prescribed entries already sum to
more than~$n$.
Substitute the fixed powers of~$z$ \ts first, and multiply the
resulting series in \ts $v,z$, discarding terms of $v$-degree
greater than~$n$.
The coefficients of \ts $\mathcal A$ \ts satisfy the same recurrence
as the \ts $\beta_e$, with the sum restricted to
\.$1 \le j \le \min(3,e)\ts$.
This computes every required row sum in polynomially many
arithmetic operations.

\smallskip
\noindent\emph{Down a column.}
Fix \ts $E$ \ts and the initial coordinates \ts $r_1,\ldots,r_k$.
In the constant-term calculation above, summing over a free
coordinate \ts $r_i$ \ts gives \ts $W(z^{\alpha_i-\kappa_i})$.
Only monomials with \ts $\alpha_i = \kappa_i$ \ts for every \ts $i>k$ \ts
survive, and they acquire the factor \ts $W(1)^{d-k}$.
Let \ts $Q(z)$ \ts be obtained from~$P_E$ \ts by extracting the target
powers of its last \ts $d-k$ \ts variables and substituting
\ts $z^{r_i}$ \ts for its first \ts $k$ \ts variables.
The sum over all completions of the row index is then
\[
 [z^{\sum_{i=1}^k \, r_i\kappa_i}]\,
 Q(z)\,W(1)^{d-k}\.\prod_{i=1}^k \. w_{r_i}(z)\ts.
\]
We compute \ts $Q(z)$ \ts in polynomial time as
in~$\S$\ref{sec:coefficient-computation}.  The remaining products
are univariate.

All polynomial degrees used here are polynomial in~$n$.
For completeness, the bit lengths are polynomial as well.
Each \ts $w_a$ \ts has sum of absolute coefficients at most \ts $4^{2n}$.
In the row computation, denominators through $v$-degree~$n$ \ts
divide \ts $n!$, by the multinomial formula.
Before multiplication by~$\Delta$, the sum of the coefficients of
$v$-degree~$j$ \ts is at most \ts $\binom{L^3+j-1}{j}$,
since each cell factor is coefficientwise bounded by \ts $(1-v)^{-1}$
after all alphabet variables are set to one.
Multiplication by the three Vandermonde determinants increases
the sum of absolute coefficients by at most \ts $(L!)^3$.
These bounds, together with the coefficient computation above,
prove condition~(ii) in exact arithmetic.

This completes the proof of Lemma~\ref{lem:rounding}.

\medskip

\section{Contributions of long cycles}\label{sec:large-degree}

\subsection{Grouping the long cycles}\label{sec:long-types}
Fix \ts $\lambda,\mu,\nu \vdash n$ \ts with \ts $n \ge 1$.
In Section~\ref{sec:arrays}, fixing the total length of the long
cycles in each cell led to characters on subdiagrams.
Here we fix the long cycle lengths and sum over their assignments
to cells.  The resulting characters are indexed by the original
partitions, so we can apply the estimates of~\cite{Slo} directly.

Collect the short cycles of total length~$r$ \ts in
\[
 Q_r \ := \ \Delta\.[v^r]\prod_c \. \mathcal A(vu_c)
 \qquad\text{for } \ 0\le r\le n\ts.
\]
A long cycle of length~$j$ \ts contributes
\.$\sum_c\ts u_c^j = p_j(X)\.p_j(Y)\.p_j(Z)\ts$
when summed over the cells.
Expanding~\eqref{eq:split} by cycle length therefore gives
\begin{equation}\label{eq:long-types}
 P \ = \ \sum_{t=0}^n \. Q_{n-t}\.\sum_{\omega\in\mathcal L_t} \.
        \frac{p_\omega(X)\.p_\omega(Y)\.p_\omega(Z)}{z_\omega}\ts.
\end{equation}

We further split each long-cycle factor by inclusion--exclusion.
This will let us use one additional coefficient variable per
alphabet, regardless of the number of long cycles.
Write \.$\omega = (d_1,\ldots,d_\ell) \in \mathcal L_t$\. in weakly
decreasing order.  The positions \ts $1,\ldots,\ell$ \ts are distinct,
even when some parts are equal.
For \ts $B \subseteq [\ell]$, put
\[
 H_j(w,X)\, := \,\prod_{i=1}^L \,(1-w^jx_i^j)^{-1}\ts,\qquad
 U_{\omega,B}(X)\, := \,(-1)^{\ell-|B|}\,[w^t]\prod_{i\in B} \,H_{d_i}(w,X)\ts.
\]
Then
\[
 \sum_{B\subseteq[\ell]} \. U_{\omega,B}(X)
 \ = \ [w^t]\prod_{i=1}^\ell \. \bigl(H_{d_i}(w,X)-1\bigr) \ = \ p_\omega(X)\ts.
\]
For the second equality, the lowest term of
\ts $H_{d_i}(w,X)-1$ \ts is \ts $w^{d_i}p_{d_i}(X)$.
Since \.$\sum_i\ts d_i = t\ts$, a term of degree~$t$ \ts must use this
lowest term from every factor.
For \ts $t = 0$, the same identity holds with empty products.

Apply this expansion in all three alphabets.
For a marked partition \.$h = (\omega,B_X,B_Y,B_Z)\ts$, define
\begin{equation}\label{eq:long-contributions}
 P_h \, := \, \frac{Q_{n-t(h)}}{z_\omega}\.
 U_{\omega,B_X}(X)\.U_{\omega,B_Y}(Y)\.U_{\omega,B_Z}(Z)\ts,
 \qquad q_h \, := \, [\mathbf x^{\boldsymbol\kappa}]\.P_h\ts.
\end{equation}
Summing over the three sets of marks and then over \ts $\omega$ \ts
recovers~\eqref{eq:long-types}.
Thus \.$P = \sum_h\ts P_h$\. and
\.$g(\lambda,\mu,\nu) = \sum_h\ts q_h\ts$.
The empty marked partition gives \ts $P_0 = Q_n$ \ts and
\ts $q_0 = \gshort$, as in~\eqref{eq:cellsplit}.

\smallskip

\subsection{Computing the coefficients and running totals}\label{sec:long-computation}
\begin{proof}[Proof of Lemma~\ref{lem:long-rounding}]
Take \ts $m = (4n+1)^{3L}$ \ts and use \ts $P_h$ \ts in place of
\ts $P_E$ \ts in~\eqref{eq:matrix}.
Each \ts $U_{\omega,B}$ \ts is homogeneous of degree \ts $t = t(h)$,
unless it is zero.  Thus every exponent in~$P_h$ \ts is at most
\.$(n-t)+t+L-1 \le 2n\ts$.
Since \.$\sum_h\ts P_h = P\ts$, the argument of
Section~\ref{sec:verifier} gives integer row sums and column sums
\ts $q_h$.
We must compute \ts $q_h$, the entries, and the running totals.

\smallskip
\noindent\emph{Coefficients and column totals.}
Fix \ts $h$ \ts and let \ts $t = t(h)$.
Expand \ts $Q_{n-t}$ \ts over its \ts $O(n^2)$ \ts short cycle types.
For a fixed type, use the determinant from
$\S$\ref{sec:coefficient-computation} with \ts $\gamma_i = 0$, and
replace \ts $\Phi(x)$ \ts by
\[
 \Phi(x)\.\prod_{a\in B_X} \.(1-w^{d_a}x^{d_a})^{-1}\ts.
\]
Taking these factors out of the rows multiplies the determinant by
\.$\prod_{a\in B_X}\ts H_{d_a}(w,X)\ts$.
Applying \.$(-1)^{\ell-|B_X|}[w^t]$\. therefore inserts exactly
\ts $U_{\omega,B_X}(X)$.
Treat \ts $Y$ \ts and~$Z$ \ts separately in the same way, multiply the
three answers, and include the factors from~\eqref{eq:long-contributions}
and the short cycle type.

Truncate \ts $\Phi(x)$ \ts at $x$-degree \ts $n-t$ \ts and the product
of the added geometric factors at $w$-degree~$t$ in each row.
The determinant has degree at most \ts $Lt$ \ts in the new variable~$w$.
The previous bounds in \ts $w_1,w_2,w_3,z$ \ts still apply.
The geometric factors have integer coefficients, so multiplying
each row by \ts $n!$ \ts still clears all denominators.
Interpolation now uses five variables, a fixed number, and takes
polynomial time.
The same computation allows any combination of target-coefficient
extractions and substitutions.  It gives both \ts $q_h$ \ts and the
polynomial \ts $Q(z)$ \ts needed for each column total in
Section~\ref{sec:verifier}.

\smallskip
\noindent\emph{Row totals.}
Order marked partitions lexicographically by \ts $t$, then by the
multiplicities of \ts $4,\ldots,n$ \ts in~$\omega$, and then by the
membership bits of \ts $B_X$, \ts $B_Y$ \ts and~$B_Z$, in that order.
Within each set of marks, read the positions \ts $1,\ldots,\ell$.
As before, a running total splits into polynomially many sums over
completions of initial segments.  Sum separately over the at most
\ts $n+1$ \ts possible values of~$t$.

If only multiplicities have been prescribed, all marks are free.
Summing over them recovers the corresponding terms in~\eqref{eq:long-types}.  The long-cycle factor is
\[
 [v^t]\prod_{j=4}^n \. \sum_{a\ge0} \.
 \frac{\bigl(v^j\.p_j(X)\.p_j(Y)\.p_j(Z)\bigr)^a}{j^a\,a!}\ts,
\]
with the sum replaced by its prescribed term at every fixed
multiplicity.  Extracting \ts $v^t$ \ts enforces the total size.

If the initial segment reaches the marks, all of \ts $\omega$ \ts is
already fixed.  In the factor for~$X$, a prescribed membership bit
contributes \ts $H_{d_i}(w,X)$ \ts when it is one and \ts $-1$ \ts when
it is zero.  A free bit contributes their sum,
\ts $H_{d_i}(w,X)-1$.
Multiply these factors and extract \ts $[w^t]$.
Do the same for~$Y$ \ts and~$Z$, then multiply by
\ts $Q_{n-t}/z_\omega$.
This is exactly the sum of the \ts $P_h$ \ts over the prescribed
initial segment.

For either kind of initial segment, substitute the row's powers
of~$z$ \ts before multiplying.
Compute \ts $Q_{n-t}$ \ts and each long-cycle factor separately,
using only \ts $z$ \ts and one coefficient variable at a time.
Truncation at degree~$n$ \ts in the coefficient variable is sufficient.
The degrees in~$z$ \ts are polynomial, and there are polynomially many
factors.  The coefficients have polynomial bit length since the
exponential denominators divide the relevant factorials,
\ts $z_\omega$ \ts divides \ts $t!$, and each truncated geometric series
has at most \ts $n+1$ \ts terms.
Thus every required sum, and hence every rounding correction,
is computable in polynomial time.

Applying the rounding rule to these entries gives~\eqref{eq:rounding}.
\end{proof}

\smallskip

\subsection{Bounding the contributions}\label{sec:long-bounds}
\begin{proof}[Proof of Lemma~\ref{lem:large-degree}]
Fix \ts $A>0$, \.$(\lambda,\mu,\nu) \in \mathcal H_A(n)^3$\. and
\ts $h \ne 0$ \ts of size \ts $t = t(h)$.
All estimates below are uniform for sufficiently large~$n$.
We first bound the coefficients introduced by the marks.
The identities
\[
 H_j(w,X)\, = \,\exp\!\left(\sum_{r\ge1} \,\frac{w^{jr}p_{jr}(X)}r\right)\ts,
 \qquad [w^{ju}]\,H_j(w,X)\, = \,\sum_{\tau\vdash u} \,\frac{p_{j\tau}(X)}{z_\tau}\ts,
\]
follow by expanding the geometric factors.  Here \ts $j\tau$ \ts
means that every part of~$\tau$ \ts is multiplied by~$j$.
Since \ts $d_i \ge 4$, the expansion of \ts $U_{\omega,B}$ \ts contains
only \ts $p_\sigma$ \ts with \ts $\sigma \in \mathcal L_t$.
Thus the marks may change the long cycle lengths in each alphabet,
but preserve their total length and leave the short cycles unchanged.

In this expansion all coefficients have the same sign.
For each \ts $u \ge 0$, their absolute values in \ts $[w^{ju}]H_j$ \ts
sum to \.$\sum_{\tau\vdash u}\ts 1/z_\tau = 1\ts$.
It follows that the sum of the absolute coefficients of
\ts $U_{\omega,B}$ \ts is the number of nonnegative integer solutions of
\.$\sum_{i\in B}\ts d_i\ts u_i = t\ts$.
Every solution satisfies \.$\sum_{i\in B}\ts u_i \le t/4\ts$,
and \ts $|B| \le t/4$.
The number of solutions is therefore at most
\.$\binom{\lfloor t/4\rfloor+|B|}{|B|} \le 2^t\ts$.

Let \ts $q_{h,a,b}$ \ts be the contribution to~$q_h$ \ts with \ts $a$ \ts
transpositions and~$b$ \ts three-cycles in \ts $Q_{n-t}$.
Set \.$s := 2a+3b+t$\. and take \ts $q_{h,a,b} = 0$ \ts when \ts $s>n$.
For \ts $s \le n$, the short cycle type is
\ts $1^{n-s}2^a3^b$, with denominator
\.$(n-s)!\,z_{23}\ts$, where \.$z_{23} := 2^a\ts a!\,3^b\ts b!\ts$.
Applying~\eqref{eq:frobenius} in each alphabet and the bound \ts $2^t$
above, then dividing by~$\gid$ \ts and using \ts $z_\omega \ge 1$, gives
\begin{equation}\label{eq:long-bound}
 \frac{|q_{h,a,b}|}{\gid}
 \ \le \ \frac{2^{3t}(n)_s}{z_{23}}\.
 \prod_{\theta=\lambda,\mu,\nu} \.
 \max_{\sigma\in\mathcal L_t} \,|r_\theta(2^a3^b\sigma)|\ts.
\end{equation}
As usual, \ts $2^a3^b\sigma$ \ts includes \ts $n-s$ \ts fixed points.
We estimate this expression in two ranges of~$s$.

\smallskip
\noindent\emph{Small support.}
Suppose \ts $s \le \sqrt{n/\log n}$.
There are at most \ts $a+b+t/4$ \ts nontrivial cycles.
By~\cite[Lemmas~3.1,\ts 4.1 and~4.2]{Slo}, for a constant~$C$ \ts
depending only on~$A$,
\[
 |r_\theta(2^a3^b\sigma)|
 \ \le \ C^s\,n^{-(s-a-b-t/4)/2}\.
       \left(n^{-1/4}+s/\sqrt n\right)^a\ts.
\]
The three character ratios, together with \ts $(n)_s \le n^s$,
contribute the power
\.$s-\frac32(s-a-b-t/4) = a/2-t/8$\. of~$n$.
For the factor attached to each transposition, use
\.$n^{1/2}(n^{-1/4}+s/\sqrt n)^3 \le 4(n^{-1/4}+s^3/n)\ts$.
Substitution into~\eqref{eq:long-bound}, followed by
\ts $8^t2^{3t} \le 64^s$, gives, after increasing~$C$,
\[
 8^t\,\frac{|q_{h,a,b}|}{\gid}
 \ \le \ C^s\,n^{-t/8}\.\frac{(n^{-1/4}+s^3/n)^a}{a!\,b!}\ts.
\]
To retain a summable factor in \ts $a,b$, let \ts $D := 2C$ \ts and use
\.$C^s = 2^{-s}\ts(D^2)^a\ts(D^3)^b\ts D^t\ts$.
The inequality \ts $x^j/j! \le e^x$ \ts for \ts $x \ge 0$ \ts gives
\[
 8^t\,\frac{|q_{h,a,b}|}{\gid}
 \ \le \ 2^{-s}\,(Dn^{-1/8})^t\.
       \exp\!\bigl(D^2(n^{-1/4}+s^3/n)+D^3\bigr)
 \ = \ O_A(2^{-s/2}n^{-1/2})\ts.
\]
Indeed, \ts $s^3/n \le s/\log n$, so the exponential is
\ts $O_A(2^{s/2})$.
Also, \ts $t \ge 4$ \ts and \ts $Dn^{-1/8}<1$ \ts for large~$n$,
which gives \.$(Dn^{-1/8})^t = O_A(n^{-1/2})\ts$.

\smallskip
\noindent\emph{Large support.}
Suppose \ts $s>\sqrt{n/\log n}$.
Column orthogonality gives
\[
 |\chi^\theta(2^a3^b\sigma)|^2
 \ \le \ (n-s)!\,z_{23}\.z_\sigma\ts,\qquad z_\sigma \ \le \ n^{t/4}\ts.
\]
For the second inequality, each factor \ts $j^m m!$ \ts of
\ts $z_\sigma$ \ts is at most \ts $(jm)^m \le n^m$, and~$\sigma$ \ts
has at most \ts $t/4$ \ts parts.
Similarly, \.$z_{23} \le n^{a+b} \le n^{(s-t)/2}\ts$.
Together with \.$f^\theta \ge \sqrt{n!}\,e^{-A\sqrt n}$\. and
\.$(n)_s \ge (n/e)^s\ts$, these bounds turn~\eqref{eq:long-bound} into
\[
 8^t\,\frac{|q_{h,a,b}|}{\gid}
 \ \le \ 64^t\,e^{3A\sqrt n}\,(n)_s^{-1/2}\,z_{23}^{1/2}\,n^{3t/8}
 \ \le \ e^{3A\sqrt n}\,(64\sqrt e)^s\,n^{-s/8}\ts.
\]
This is at most \ts $2^{-s}n^{-1/2}$ \ts for all sufficiently large~$n$.
Indeed, \ts $s\ts\log n \ge \sqrt{n\log n}$, so the negative term
\ts $-(s/8)\log n$ \ts in its logarithm dominates
\ts $3A\sqrt n+O(s)+(\log n)/2$ \ts uniformly in this range.

In both ranges the bound is summable over \ts $a,b$, since
\.$\sum_{a,b\ge0}\ts 2^{-(2a+3b+t)/2} = O(1)\ts$.
We obtain the asserted estimate for~$q_h$.
Finally, there are at most \ts $4^t$ \ts marked partitions of size~$t$
by~\eqref{eq:long-count}, so
\[
 \sum_{h\ne0} \. \frac{|q_h|}{\gid}
 \ \le \ O_A(n^{-1/2})\.\sum_{t\ge4} \. 4^t\,8^{-t} \ = \ o(1)\ts.
\]
Since \.$g(\lambda,\mu,\nu) \sim \gid$\. by~\cite[Thm~1.1]{Slo} and
\.$g(\lambda,\mu,\nu) = q_0+\sum_{h\ne0}\ts q_h\ts$,
it follows that \ts $q_0 \sim \gid$.
\end{proof}

\medskip

\section{Character-table row sums}\label{sec:row-sums}

We return to Stanley's second question.  The proof is independent
of the Kronecker estimates in Sections~\ref{sec:density}--\ref{sec:large-degree}.
For a diagram whose first row and column are bounded away from~$n$,
we separate the classes moving only a bounded number of letters.
For a diagram with a long row or column we instead expand a Schur
function along its first row.  In both cases we use the following
elementary observation.

\smallskip

\begin{lemma}\label{row:count}
Let \ts $F(x)=H(x)+\sum_t\ts w(x,t)$, with integer summands.
Suppose the indices~$t$ \ts have polynomial length and can be
recognized in polynomial time.  Suppose further that we can compute
\ts $H(x)$, \ts $w(x,t)$, integer bounds \ts $b(x,t)\ge|w(x,t)|$
\ts and their sum \ts $U(x):=\sum_t\ts b(x,t)$ \ts in polynomial time.
If \ts $H(x)\ge U(x)$ \ts for all~$x$, then \ts $F\in\sharpP$.
\end{lemma}

\smallskip

\begin{proof}
Accept precisely the witnesses
\[
 \begin{aligned}
 (0,r) &\quad\text{with}\quad 0\le r<H-U\ts,\\
 (1,t,r) &\quad\text{with valid }t\text{ and}\quad
                     0\le r<b(x,t)+w(x,t)\ts.
 \end{aligned}
\]
Their number is \.$H-U+\sum_t\ts(b+w)=F(x)\ts$.
Use unique encodings and zero padding to one polynomial length.
\end{proof}

\smallskip

In each application we restrict to a family recognizable in
polynomial time and reject inputs outside the family.  It suffices
to prove \ts $H\ge U$ \ts for large~$n$.  We can check this
inequality and compute the finitely many exceptional row sums
directly.

\smallskip

\subsection{First row and column bounded away from \texorpdfstring{$n$}{n}}

The following inclusion--exclusion argument allows us to
compute one term at a time, even when the cycle type has many
different parts.

\smallskip

\begin{lemma}\label{row:integer-pieces}
Fix an integer \ts $D\ge1$.  Let \ts $\eta\vdash n$ \ts have \ts $m_j$ \ts parts
equal to~$j$ \ts for \ts $j\le D$, and remaining parts
\ts $d_1\ge\cdots\ge d_v>D$. Let \ts $s=n-m_1$ \ts and
\.$r=\lfloor s/(D+1)\rfloor\ts$.
For every \ts $\lambda\vdash n$, there are polynomial-time computable
integers \ts $u_{\eta,A}$,
indexed by \ts $A\subseteq[v]$, such that
\[
 \chi^\lambda(\eta) \ = \ \sum_{A\subseteq[v]} \.
       (-1)^{v-|A|}\ts u_{\eta,A}\ts,
 \qquad
 |u_{\eta,A}| \ \le \ 4^r\.
       \max_{\substack{\zeta\vdash n\\k(\zeta)=s}}\,
       |\chi^\lambda(\zeta)|\ts.
\]
\end{lemma}

\smallskip

\begin{proof}
Put \ts $L=\ell(\lambda)$, \ts $X=(x_1,\ldots,x_L)$ \ts and
\ts $h=\sum_i\ts d_i$.  Define
\[
 Q_A(X) \ := \ \left(\prod_{j=1}^{D} \. p_j(X)^{m_j}\right)
       \. [w^h]\,\prod_{i\in A}\,\prod_{b=1}^{L} \.
                (1-w^{d_i}\ts x_b^{d_i})^{-1}\ts,
 \qquad u_{\eta,A} \ := \ [s_\lambda]\,Q_A\ts.
\]
Here \ts $[s_\lambda]$ \ts extracts a Schur coefficient, which is
integral since \ts $Q_A$ \ts is an integral symmetric polynomial.
Inclusion--exclusion requires every index~$i$ \ts to occur.
Since \ts $h=\sum_i\ts d_i$, each occurs exactly once, giving
\.$\sum_A\ts(-1)^{v-|A|}\ts Q_A=p_\eta\ts$.
The Frobenius formula proves the identity.

To bound the individual terms, use
\[
 [w^{da}]\,\prod_b \. (1-w^d\ts x_b^d)^{-1}
 \ = \ \sum_{\tau\vdash a} \. \frac{p_{d\tau}(X)}{z_\tau}\ts,
 \qquad \sum_{\tau\vdash a} \. z_\tau^{-1} \ = \ 1\ts,
\]
where \ts $d\tau$ \ts multiplies every part of~$\tau$ \ts by~$d$.
Thus each factor has a power-sum expansion with nonnegative coefficients
summing to one at every allowed degree.
For the long factors the sum of coefficients at degree~$h$ \ts is
therefore the number of solutions \ts $\sum_{i\in A}\ts d_i\ts u_i=h$
\ts in nonnegative integers.  Since \ts $h\le s$ \ts and \ts $d_i>D$,
we have \ts $\sum_{i\in A}\ts u_i\le r$ \ts and \ts $|A|\le r$.
There are at most \ts $\binom{r+|A|}{|A|}\le4^r$ \ts solutions.
None of the new parts is one, so the support size is still~$s$.
This proves the bound.

For computation, set \ts $F_m=0$ \ts for \ts $m<0$, and otherwise put
\[
 F_m \ := \ [x^m]\,\exp\!\left(\sum_{j=1}^{D} \. u_j\ts x^j\right)
                    \. \prod_{i\in A} \. (1-w^{d_i}\ts x^{d_i})^{-1}\ts.
\]
Extract \ts $X^{\lambda+\rho}$ \ts from \ts $\Delta(X)Q_A(X)$.
Expanding the exponential as in~$\S$\ref{sec:coefficient-computation}
gives
\[
 u_{\eta,A} \ = \ \left(\prod_{j=1}^{D} \. m_j!\right)
       \. [u_1^{m_1}\cdots u_D^{m_D}\ts w^h]\,
       \det(F_{\lambda_i-i+j})_{i,j=1}^{L}\ts.
\]
All indices are at most \ts $n$.  The entries have \ts $D+1$ \ts variables,
degree at most~$n$ \ts in each, and denominators dividing~$n!$.
Each coefficient is a sum of at most~$(n+1)^{n+D}$ \ts terms, so its
bit length is polynomial.  The determinant has degree at most~$n^2$ \ts
in each variable.  Evaluation and interpolation on the integer grid
\ts $\{0,\ldots,n^2\}^{D+1}$ \ts therefore take polynomial time for fixed~$D$.
\end{proof}

\smallskip

\begin{proposition}\label{row:interior}
For every fixed rational \ts $0<\delta<1$, a function in~$\sharpP$ \ts
agrees with \ts $a_\lambda$ \ts on unary inputs satisfying
\.$\max\{\lambda_1,\lambda'_1\}\le(1-\delta)n\ts$.
\end{proposition}

\smallskip

\begin{proof}
For these partitions, Roichman's character bound~\cite[Thm~4.3]{Ro}
gives a rational constant \ts $0<q<1$, depending only on~$\delta$,
such that for \ts $n>4$,
\begin{equation}\label{row:roichman}
 |r_\lambda(\eta)| \ \le \ q^{k(\eta)}\ts.
\end{equation}
Take \ts $D$ \ts so large that \ts $a:=q\ts8^{1/(D+1)}<1$.
Since \ts $p(s)$ \ts grows subexponentially by~\eqref{eq:HR},
we can then fix~$M$ \ts such that
\begin{equation}\label{row:tail}
 \sum_{s>M} \. p(s)\ts a^s \ < \ c/4\ts,
 \qquad\text{where}\qquad
 c \ := \ \prod_{j\ge2} \. (1+q^j)^{-1} \ > \ 0\ts.
\end{equation}
Define
\[
 H \ := \ \sum_{\substack{\eta\vdash n\\k(\eta)\le M}} \.
                    \chi^\lambda(\eta)\ts.
\]
The number of these types is bounded in terms of~$M$ \ts alone.  Lemma~\ref{row:integer-pieces},
with cutoff~$M$, computes each character using its single term~$A=\varnothing$.
Thus \ts $H$ \ts is polynomial-time computable.
We claim that, uniformly in~$\lambda$,
\begin{equation}\label{row:head}
 H \ \ge \ (c/2)\ts f^\lambda
 \qquad\text{for all sufficiently large }\ n\ts.
\end{equation}

Assume \ts $n\ge M$ \ts and write \ts $r_j=r_\lambda(j)$.
The product \ts $\prod_{j=2}^n\ts(1-r_j)^{-1}$ \ts is at least~$c$,
since \ts $|r_j|\le q^j$.  Expand each factor in a geometric series.
Terms of total cycle length~$s$ \ts correspond to partitions of~$s$
\ts with parts in \ts $\{2,\ldots,n\}$.  Those with \ts $s>M$ \ts
therefore have sum of absolute values at most
\.$\sum_{s>M}\ts p(s)\ts q^s<c/4\ts$.  Each remaining term is \ts $\prod_i\ts r_{j_i}$
\ts for a multiset \ts $j_1,\ldots,j_b$ \ts with \ts $\sum_i\ts j_i\le M$.
For independent uniform cycles~$\sigma_i$ \ts of these lengths,
Schur's lemma gives
\[
 \prod_i \. r_{j_i} \ = \
       \mathbb E\,r_\lambda(\sigma_1\cdots\sigma_b)\ts.
\]
Their supports intersect with probability at most~$M^2/n$.
When the supports are disjoint the product has type
\ts $(j_1,\ldots,j_b)$, omitting fixed points.  Since character
ratios have absolute value at most one, replacing the product
\ts $\prod_i\ts r_{j_i}$ \ts by the ratio at this type costs
at most \ts $2M^2/n$.
There are only finitely many such multisets, so
\.$H/f^\lambda\ge3c/4-O_M(1/n)\ts$, proving~\eqref{row:head}.

For each type~$\eta$ \ts with \ts $s=k(\eta)>M$, use the labels \ts $t=(\eta,A)$ \ts in
Lemma~\ref{row:integer-pieces}, with
\[
 w_t \ := \ (-1)^{v-|A|}\ts u_{\eta,A}\ts,\qquad
 b_t \ := \ b_s \ := \
       \left\lfloor4^{\lfloor s/(D+1)\rfloor}\.
                         f^\lambda\ts q^s\right\rfloor\ts.
\]
Then \ts $|w_t|\le b_s$.  For \ts $0\le s\le n$, the number of pairs
\ts $(\eta,A)$ \ts with support~$s$ \ts is
\[
 W_s \ = \ [x^s]\,\prod_{2\le j\le D} \. (1-x^j)^{-1}
                  \. \prod_{D<j\le n} \. (1-2x^j)^{-1}\ts.
\]
Indeed, every cycle longer than~$D$ \ts has one membership bit for~$A$.
Truncated multiplication computes \ts $W_s$ \ts and
\.$U=\sum_{s=M+1}^{n}\ts W_s\ts b_s$\. in polynomial time.
There are at most \ts $p(s)$ \ts types and \ts $2^{\lfloor s/(D+1)\rfloor}$
\ts subsets per type.  Hence
\[
 U \ \le \ f^\lambda\.\sum_{s>M} \. p(s)\ts a^s
   \ < \ (c/4)\ts f^\lambda \ \le \ H\ts.
\]
Apply Lemma~\ref{row:count}.  Its second type of witness is \ts $(1,\eta,A,r)$ \ts with
\.$0\le r<b_s+(-1)^{v-|A|}\ts u_{\eta,A}\ts$.
\end{proof}

\smallskip

\subsection{A long first row or first column}

Put \ts $\varepsilon:=10^{-4}$ \ts and suppose
\ts $\max\{\lambda_1,\lambda'_1\}\ge(1-\varepsilon)n$.
Transposing if necessary, write the diagram as \ts $(N,\theta)$,
where \ts $k:=|\theta|\le\varepsilon n$ \ts and \ts $N=n-k$.
Set \ts $\gamma_j=1$ \ts for all~$j$ \ts if we used~$\lambda$,
and \ts $\gamma_j=(-1)^{j-1}$ \ts if we used~$\lambda'$.
Put \.$\gamma_\eta=\prod_j\ts\gamma_j^{m_j(\eta)}$\. and
\[
 a^\gamma_{(N,\theta)} \ := \ \sum_{\eta\vdash n} \.
            \gamma_\eta\ts\chi^{(N,\theta)}(\eta)\ts.
\]
The two choices give \ts $a_{(N,\theta)}$ \ts and
\ts $a_{(N,\theta)'}$, respectively, since
\ts $\chi^{\lambda'}=\operatorname{sgn}\ts\chi^\lambda$.  Define
\[
 P_\gamma(x) \ := \ \prod_{j\ge1} \. (1-\gamma_j\ts x^j)^{-1}\ts,
 \qquad B_l(M) \ := \ [x^M]\,P_\gamma(x)\ts(1-x)^{-l}\ts.
\]
The coefficients \ts $p_\gamma(r):=[x^r]\ts P_\gamma(x)$ \ts count
ordinary partitions in the first case.  In the second case, using
\ts $(1+x^{2j})^{-1}=(1-x^{2j})/(1-x^{4j})$ \ts gives
\[
 P_\gamma(x) \ = \ \prod_{j\text{ odd}} \.
 \frac{1-x^{2j}}{1-x^j} \ = \ \prod_{j\text{ odd}} \. (1+x^j)\ts.
\]
This counts partitions into distinct odd parts or, equivalently,
self-conjugate partitions by their diagonal hook lengths.
In particular, all \ts $B_l(M)$ \ts are nonnegative.

\smallskip

\begin{lemma}\label{row:edge-expansion}
For \ts $0\le i\le k$ \ts and \ts $\alpha\vdash k-i$, put
\[
 C_{i,\alpha} \ := \ \gamma_\alpha\ts[x^{N+i}]\,P_\gamma(x)
          \.\prod_{j\ge1} \. (1-\gamma_j\ts x^j)^{-m_j(\alpha)}\ts.
\]
Then
\begin{equation}\label{row:expansion}
 a^\gamma_{(N,\theta)} \ = \ \sum_{i=0}^{k} \. (-1)^i\ts
       \sum_{\alpha\vdash k-i} \.
          C_{i,\alpha}\ts\chi^{\theta/(1^i)}(\alpha)\ts.
\end{equation}
Here \ts $\chi^{\theta/(1^i)}=0$ \ts if \ts $(1^i)\not\subseteq\theta$.
The term \ts $(i,\alpha)=(0,(1^k))$ \ts is
\ts $H=f^\theta\ts B_k(N)$, and
\.$|C_{i,\alpha}|\le B_{\ell(\alpha)}(N+i)\ts$.
\end{lemma}

\smallskip

\begin{proof}
The first-row expansion of Jacobi--Trudi~\cite[Ch.~I,\ts $\S$5]{Mac} is
\[
 s_{(N,\theta)} \ = \ \sum_{i=0}^{k} \.
                (-1)^i\ts h_{N+i}\ts s_{\theta/(1^i)}\ts.
\]
Expand both factors in power sums.  A term indexed by
\ts $\alpha\vdash k-i$ \ts and \ts $\beta\vdash N+i$ \ts contributes
to cycle type \ts $\eta=\alpha\cup\beta$, the multiset union of
their parts.  By the Frobenius expansion, its contribution to the
character of the product is
\[
 \frac{z_\eta}{z_\alpha\ts z_\beta}\.\chi^{\theta/(1^i)}(\alpha)
 \ = \ \prod_{j\ge1}\.\binom{m_j(\alpha)+m_j(\beta)}{m_j(\alpha)}
       \.\chi^{\theta/(1^i)}(\alpha)\ts.
\]
For fixed~$\alpha$, multiply by \ts $\gamma_\alpha\ts\gamma_\beta$
\ts and sum over~$\beta$.  The binomial series for
\ts $(1-\gamma_j\ts x^j)^{-1-m_j(\alpha)}$ \ts gives exactly
the factor \ts $C_{i,\alpha}$ \ts in~\eqref{row:expansion}.
For the bound, take absolute values in the \ts $\ell(\alpha)$ \ts extra
geometric factors.  Each is then bounded coefficientwise by~$(1-x)^{-1}$.
\end{proof}

\smallskip

\begin{lemma}\label{row:edge-bound}
For all sufficiently large~$n$, uniformly for \ts $k\le\varepsilon n$,
\[
 \sum_{\substack{0\le i\le k,\ \alpha\vdash k-i\\
                   (i,\alpha)\ne(0,(1^k))}} \.
       B_{\ell(\alpha)}(N+i) \ \le \ \frac17\ts B_k(N)\ts.
\]
\end{lemma}

\smallskip

\begin{proof}
We will show that each extra factor of \ts $(1-x)^{-1}$ \ts
increases the coefficient by at least a factor of~$16$, even if
we lower its index by one.  First, for \ts $0\le l\le k$,
\ts $N\le M\le n$ \ts and \ts $1\le t\le64$, we claim
\begin{equation}\label{row:shift}
 B_l(M) \ \le \ 4\ts B_l(M-t)\ts.
\end{equation}
The partition asymptotics~\cite{HR} and~\cite[$\S$5.1]{Wildon} give
\ts $p_\gamma(r)/p_\gamma(r-t)\to1$ \ts for fixed~$t$,
which settles \ts $l=0$.
For \ts $l\ge1$, expand \.$B_l(M)=\sum_{r=0}^{M}\ts p_\gamma(r)\ts b_l(M-r)\ts$,
where \ts $b_l(u)=\binom{u+l-1}{l-1}$.
For \ts $r\ge M/2$, shift \ts $r$ \ts to \ts $r-t$ \ts and use
\ts $p_\gamma(r)\le2p_\gamma(r-t)$.
For \ts $r<M/2$, let \ts $u=M-r$ \ts and use
\[
 \frac{b_l(u)}{b_l(u-t)} \ = \
       \prod_{v=0}^{t-1} \. \left(1+\frac{l-1}{u-v}\right)
       \ \le \ (1+3\varepsilon)^{64} \ < \ 2\ts.
\]
These bounds hold uniformly for large~$n$, since
\ts $u\ge(1-\varepsilon)n/2$ \ts and \ts $l\le\varepsilon n$.
Each part of the convolution is at most~$2B_l(M-t)$,
proving~\eqref{row:shift}.

For \ts $b\in\{0,1\}$, the sum \ts $B_{l+1}(M-b)=\sum_{u=0}^{M-b}\ts B_l(u)$
\ts contains the 64 terms \ts $B_l(M-t)$.  Thus
\begin{equation}\label{row:add-factor}
 B_l(M) \ \le \ \frac1{16}\ts B_{l+1}(M-b)\ts.
\end{equation}
For a pair \ts $(i,\alpha)$, let
\.$d=k-\ell(\alpha)=i+\sum_{j\ge2}\ts(j-1)\ts m_j(\alpha)\ts$.
Apply~\eqref{row:add-factor} \ts $d$ \ts times, using \ts $b=1$ \ts exactly
\ts $i$ \ts times.  All intermediate indices remain in the stated ranges,
giving
\[
 B_{\ell(\alpha)}(N+i) \ \le \ 16^{-d}\ts B_k(N)\ts.
\]
For fixed~$d$, choosing~$i$ \ts and the parts \ts $j-1$ \ts arising from
the nonunit parts of~$\alpha$ \ts determines the pair.
There are therefore at most \ts $\sum_{u=0}^{d}\ts p(u)\le2^d$ \ts pairs.
Only the excluded pair has \ts $d=0$.  Thus the sum in the lemma is at most
\.$B_k(N)\ts\sum_{d\ge1}\ts8^{-d}=B_k(N)/7\ts$.
For \ts $k=0$, the sum is empty.
\end{proof}

\smallskip

\begin{proposition}\label{row:edge}
A function in~$\sharpP$ \ts agrees with \ts $a_\lambda$ \ts on unary
inputs satisfying \.$\max\{\lambda_1,\lambda'_1\}\ge(1-\varepsilon)n\ts$.
\end{proposition}

\smallskip

\begin{proof}
Use the expansion above and set
\[
 H \ := \ f^\theta\ts B_k(N)\ts,\qquad
 U \ := \ f^\theta\.
       \sum_{(i,\alpha)\ne(0,(1^k))} \.
                    B_{\ell(\alpha)}(N+i)\ts.
\]
The hook-length formula and truncated products compute~$H$ \ts and
every \ts $C_{i,\alpha}$ \ts and \ts $B_l(M)$ \ts in polynomial time.
To compute~$U$, group partitions~$\alpha$ \ts by size and length, using
the coefficients of \ts $\prod_{j=1}^{k}(1-yx^j)^{-1}$ \ts through
degree~$k$ \ts in~$x$.  All numbers have polynomial bit length, and
Lemma~\ref{row:edge-bound} gives \ts $U\le H/7$ \ts for large~$n$.

Every \ts $T\in\SYT(\theta)$ \ts is allowed as a label.  The following
tests determine \ts $s_{i,\alpha}(T)\in\{-1,0,1\}$.
Require the first~$i$ \ts entries to occupy~$(1^i)$.
Divide the remaining entries into consecutive blocks of sizes
\ts $\alpha_1,\alpha_2,\ldots$, and require each block to be a border
strip filled in row order, from top to bottom and left to right.
If a requirement fails, set \ts $s_{i,\alpha}(T)=0$.  Otherwise take the
product of the border-strip signs.  For each chain of rim hooks the prescribed order gives exactly
one standard tableau.  Indeed, earlier blocks form a Young diagram,
and within a block the entries increase along rows and down columns.
Reading the blocks backwards removes the hooks in reverse order.
The Murnaghan--Nakayama rule is independent of the order of
the cycle lengths, so
\[
 \sum_{T\in\SYT(\theta)} \. s_{i,\alpha}(T)
       \ = \ \chi^{\theta/(1^i)}(\alpha)\ts.
\]
All these conditions can be checked in polynomial time.

Besides \ts $(0,r)$ \ts with \ts $0\le r<H-U$, accept the witnesses
\ts $(1,i,\alpha,T,r)$, where \ts $0\le i\le k$,
\ts $\alpha\vdash k-i$, \ts $T\in\SYT(\theta)$,
\ts $(i,\alpha)\ne(0,(1^k))$ \ts and
\[
 0 \ \le \ r \ < \ B_{\ell(\alpha)}(N+i)
            \. + \. (-1)^i\ts C_{i,\alpha}\ts s_{i,\alpha}(T)\ts.
\]
The upper bound is nonnegative by Lemma~\ref{row:edge-expansion}.
Its first term sums to~$U$.  The second gives exactly the corrections
to~$H$ \ts in~\eqref{row:expansion}.
Thus the witness count is \ts $a^\gamma_{(N,\theta)}$.
\end{proof}

\smallskip

\begin{proof}[Proof of Theorem~\ref{thm:row-sums}]
The empty partition has row sum one.  For \ts $n\ge1$, use
Proposition~\ref{row:interior} with \ts $\delta=\varepsilon$ \ts when
\.$\max\{\lambda_1,\lambda'_1\}\le(1-\varepsilon)n\ts$,
and Proposition~\ref{row:edge} otherwise.
If \ts $n\le4$ \ts or \ts $H<U$, compute the row sum directly and
count integer witnesses.  The estimates above confine this branch
to finitely many sizes.  All constants are fixed independently of
the input.  We reject malformed inputs.
\end{proof}

\medskip

\section{Final remarks}\label{sec:final-remarks}


\smallskip

\subsection{Individual Kronecker coefficients}
A counting rule for all Kronecker coefficients would immediately
give one for~$a_\lambda$.  By~\eqref{eq:kronrows}, one could simply
choose \ts $\mu\vdash n$ \ts and a witness for \ts $g(\lambda,\mu,\mu)$.
Our proof of Theorem~\ref{thm:row-sums} gives no way to recover the
summand indexed by a particular~$\mu$.

One might try to count individual Kronecker coefficients by the
same division into two cases as in Section~\ref{sec:row-sums}.
In fact, the unrestricted problem reduces to \emph{each} case,
even if we impose the restriction on all three diagrams.

\smallskip
\noindent\emph{A long first row.}
For a partition~$\alpha$, put
\.$\alpha[m]:=(m-|\alpha|,\alpha_1,\alpha_2,\ldots)$\. whenever
\ts $m\ge|\alpha|+\alpha_1$.  The \defn{reduced Kronecker coefficient}
\ts $\overline g(\alpha,\beta,\gamma)$ \ts is the eventual value of
\ts $g(\alpha[m],\beta[m],\gamma[m])$ \ts as \ts $m\to\infty$.
By~\cite[Thm~1]{IP}, given \ts $\lambda,\mu,\nu\vdash n$, one can
construct in polynomial time partitions \ts $\alpha,\beta,\gamma$
\ts of sizes \ts $O(n^2)$ \ts such that
\[
 g(\lambda,\mu,\nu) \ = \ \overline g(\alpha,\beta,\gamma)
 \ = \ g\bigl(\alpha[m],\beta[m],\gamma[m]\bigr)\ts,
 \qquad m \ := \ (2+|\alpha|+|\beta|+|\gamma|)^2\ts.
\]
The second equality follows from the stability bound
in~\cite[$\S$9.3]{Pak}.  Thus we can arrange that each diagram
has at most \ts $\sqrt m$ \ts boxes below its first row.

\smallskip
\noindent\emph{Short first row and column.}
Write \ts $(a^b)$ \ts for the rectangle with~$b$ \ts parts equal
to~$a$, and add partitions componentwise, appending zeros as needed.
Applying~\cite[Lemma~1]{IP} \ts exactly $n$ \ts times, with both dimensions
equal to~$n$, gives
\[
 g(\lambda,\mu,\nu) \ =
 \ g\bigl(\lambda+((n^2)^n),\,
          \mu+((n^2)^n),\,
          \nu+(n^{n^2})\bigr)\ts.
\]
Now \ts $m=n^3+n$.  Each first row and first column has length
at most \ts $n^2+n\le2m^{2/3}$.  Both constructions take polynomial
time in the unary encoding.

\vskip.7cm

\subsection*{Acknowledgements}
We are thankful to Christian Ikenmeyer, Colleen Robichaux and 
Sylvester Zhang for helpful discussion, and to Greta Panova for
pointing out the {\tt Hexagon} preprint \cite{Nwa26}, which caused
us to immediately stop writing and post the current version on the
{\tt arXiv}.

\vskip.5cm

\subsection*{AI disclosure}
The initial idea to apply the effective subtraction of Pak--Robichaux
and character bounds to both Kronecker coefficients and row sums is due
to the authors.  ChatGPT 6.2 Astra came up with the technical estimates
and wrote a first draft of the manuscript, which we were in the process
of revising.  Soon after the release of ChatGPT 6.3, we learned of
Nwabuisi's preprint~\cite{Nwa26}, which takes a remarkably similar
approach but is longer and quite a bit more technical.
We hypothesize that the updated AI model learned of our approach,
which was implicitly revealed by the right prompt.   While the
circumstances forced us to release this partly unedited version, 
we expect to finish the editing in the near future.  


\vskip.5cm

\end{document}